\documentclass[11pt]{article}

\usepackage[margin=1in]{geometry}
\usepackage[utf8]{inputenc}
\usepackage{amsmath,amssymb,amsfonts,bm}
\usepackage{graphicx}
\usepackage{subcaption}
\usepackage{rotating}
\usepackage{placeins}
\usepackage{flafter}
\usepackage{booktabs}
\usepackage{hyperref}
\usepackage{cleveref}
\usepackage{algorithm}
\usepackage{algpseudocode}

\renewcommand{\hat}[1]{\widehat{#1}} 
 
\newcommand{\diff}[1]{\mathop{}\!\mathrm{d}#1}
\newcommand{\pd}[2]{\frac{\partial #1}{\partial #2}}

\newcommand{\nor}[1]{\left\| #1 \right\|} 
\newcommand{\LRp}[1]{\left( #1 \right)} 
\newcommand{\LRa}[1]{\left\langle #1 \right\rangle} 
\newcommand{\LRb}[1]{\left| #1 \right|} 
\newcommand{\LRc}[1]{\left\{ #1 \right\}} 
\newcommand{\LRl}[1]{\left. #1 \right|} 
\newcommand{\avg}[1] {\ensuremath{\LRc{\!\!\LRc{#1}\!\!}}}

\newcommand{\fnt}[1]{\bm{\mathsf{ #1}}}

\newcommand{\tu}{\bm{\mathsf{u}}}

\newcommand{\tx}{\bm{\mathsf{x}}}
\newcommand{\tM}{\bm{\mathsf{M}}}
\newcommand{\tD}{\bm{\mathsf{D}}}
\newcommand{\tQ}{\bm{\mathsf{Q}}}

\newcommand{\tE}{\bm{\mathsf{E}}}

\newcommand{\tzero}{\bm{\mathsf{0}}}

\newcommand{\hatD}{\widehat{D}}
\newcommand{\Nc}{N_c}

\title{A comparison of high order entropy stable\\ discontinuous Galerkin methods for compressible flows}

\author{Raymond Park\thanks{Oden Institute, UT Austin} \and Jesse Chan\thanks{Oden Institute and Department of Aerospace Engineering and Engineering Mechanics, UT Austin. \texttt{jesse.chan@oden.utexas.edu}}}

\date{AIAA SciTech 2027}

\begin{document}
\maketitle

\begin{abstract}
High-order entropy stable discontinuous Galerkin (DG) methods for compressible flows satisfy a cell entropy inequality by construction. These methods have mainly relied on a ``flux-differencing'' framework involving entropy-conservative (EC) two-point fluxes and summation-by-parts operators to obtain semi-discrete entropy stability. In this work, we investigate entropy correction approaches as an alternative to EC flux differencing. 

We focus on two entropy corrections. The first is entropy correction artificial viscosity (ECAV), a correction based on an entropy dissipative artificial viscosity. The second is an element-wise convex blending between a high order DG method and an entropy stable low order finite volume-like formulation method which we refer to as entropy correction limiting (ECL). This work compares ECAV and ECL against EC flux differencing and heuristic shock capturing schemes for representative problems in compressible flows. 
\end{abstract}

\section{Introduction}
\label{sec:introduction}

High-order discontinuous Galerkin spectral element methods (DGSEM) are widely used for compressible gas dynamics and related applications~\cite{hesthaven2007nodal, wang2013high}. For nonlinear conservation laws, entropy inequalities provide a mechanism for selecting physically relevant weak solutions and improving robustness under under-resolved features~\cite{dafermos2005hyperbolic, tadmor2003entropy}. Entropy-stable (or split-form) DG discretizations based on summation-by-parts operators and flux differencing~\cite{gassner2016split, chen2017entropy, fisher2013discretely} yield a semi-discrete cell entropy inequality when paired with entropy-conservative two-point numerical fluxes~\cite{ranocha2020entropy}. However, explicit expressions for entropy conservative fluxes may be unavailable or expensive to calculate for certain equations, and there are some open questions related to the linear stability of split-form schemes for under-resolved flows \cite{gassner2022stability, ranocha2021preventing}. An alternative approach to recovering a cell entropy inequality is to simply add an entropy dissipative correction \cite{chan2025entropyAV, abgrall2022reinterpretation, abgrall2018general}. This can be done using artificial viscosity or through an element-local convex blending of high-order DG with a low-order subcell finite volume scheme \cite{zhang2025discontinuous, hennemann2021provably, lin2023high, christner2025entropy, vilar2024local, persson2006sub}. The latter entropy correction limiting (ECL) approach is a straightforward simplification of previous work on subcell blending \cite{christner2025entropy, lin2023high}, and avoids introducing a viscous DG discretization \cite{chan2025entropyAV, van2026choice}. However, ECL has currently only been developed for collocation-type schemes.

Finally, we note that artificial viscosities guided by entropy residuals are well-established in the literature \cite{majda1979numerical, tadmor1987numerical, guermond2011entropy, lv2016entropy, jain2021stable, berthon2023artificial}, but typically introduce shock-capturing parameters. While the entropy correction approaches introduced here can be easily combined with shock capturing, they are intended to add only the minimal amount of entropy dissipation necessary to enforce a specific cell entropy inequality, and in this sense are parameter-free. 


\section{Nonlinear conservation laws}

For simplicity of presentation, we ignore the treatment of viscous terms for now and focus on the one-dimensional setting. The extension to multiple dimensions is straightforward. 
A one-dimensional nonlinear hyperbolic conservation law with $\Nc$ components is given by:
\begin{equation}
  \pd{\bm{u}}{t} + \pd{\bm{f}(\bm{u})}{x} = 0,
  \qquad
  \bm{u} \in \mathbb{R}^{\Nc},
  \qquad
  \bm{f}(\bm{u}) : \mathbb{R}^{\Nc} \to \mathbb{R}^{\Nc}.
  \label{eq:linchan_conservation}
\end{equation}
We are interested in systems with an associated convex mathematical entropy $S(\bm{u})$, whose physically relevant solutions (defined as the limit solutions for an appropriately defined vanishing viscosity) satisfy an entropy inequality:
\begin{equation}
  \pd{S(\bm{u})}{t} + \pd{ F(\bm{u})}{x} \le 0,
  \label{eq:linchan_entropy}
\end{equation}
where $F(\bm{u})$ is the scalar entropy flux satisfying the following identity:
\begin{equation}
  \left(\nabla_{\bm{u}} F(\bm{u})\right)^T
  = \bm{v}^T \nabla_{\bm{u}} \bm{f}(\bm{u}),
  \qquad
\bm{v}(\bm{u}) = \nabla_{\bm{u}} S(\bm{u}).
  \label{eq:linchan_entropy_flux_identity}
\end{equation}
Here, $\bm{v}(\bm{u})$ denote the entropy variables. A cell entropy balance is obtained by integrating the entropy inequality~\eqref{eq:linchan_entropy} over a domain $D$ and applying integration by parts and the chain rule:
\begin{equation}
  \int_D \pd{S(\bm{u})}{t}\,\diff{x}
  + \int_{\partial D} (\bm{v}^T \bm{f}(\bm{u}) - \psi(\bm{u}))n \le 0,
  \label{eq:linchan_cell_entropy}
\end{equation}
where $\psi(\bm{u}) = \bm{v}^T \bm{f}(\bm{u}(\bm{v})) - F(\bm{u}(\bm{v}))$ is referred to as the entropy potential. To avoid needing to discretize the temporal derivative, we will enforce an equivalent spatial identity \cite{chan2025entropyAV, van2026choice}
\begin{equation}
\int_D -\pd{\bm{v}}{x}^T \bm{f}(\bm{u}) + \int_{\partial D}\psi(\bm{u})n \ge 0.
\label{eq:entropy_identity}
\end{equation}

\section{Numerical discretization}
\label{sec:linchan_discretizations}

The entropy correction strategies employed in this work are based on calculating violations of a cell entropy inequality for a high-order accurate discretization and offsetting them by introducing a minimal entropy dissipation. This can be done in multiple ways, for example by introducing an entropy dissipative artificial viscosity \cite{chan2025entropyAV} or using a low-order structure-preserving discretization resembling a subcell finite volume formulation \cite{chan2026nodal}. In this section, we provide a brief introduction to the two types of discretizations that form the basis of the proposed limiting strategy. We restrict ourselves to one dimension for simplicity of presentation, but the idea is straightforward to extend to two and three dimensions. 

For both discretizations, the domain $\Omega$ is decomposed into non-overlapping quadrilateral elements $D^k$, each of which is the image of a reference element $\hatD$ under an invertible mapping $\bm{\Phi}^k$. In 1D, the reference approximation basis of degree $N$ is defined as the Lagrange basis on Legendre--Gauss--Lobatto (LGL) quadrature nodes $\{\hat{x}_i\}_{i=1}^{N+1}$. 

\subsection{Discretization notation}
We adopt the notation convention introduced in~\cite{christner2025entropy, lin2023high}. Bold fonts (for example, $\bm{A}$ and $\bm{u}$) refer to vector and matrix quantities, respectively. Spatially discrete quantities are written in bold sans serif font (e.g., $\fnt{x}$). To ensure clarity, continuous real functions evaluated over spatially discrete quantities are interpreted as point-wise evaluations.
For instance,
\begin{equation}
  \tx =
  \begin{bmatrix}
    \bm{x}_1 \\ \vdots \\ \bm{x}_n
  \end{bmatrix},
  \qquad
  u : \mathbb{R} \to \mathbb{R},
  \qquad
  u(\tx) =
  \begin{bmatrix}
    u(\bm{x}_1) \\ \vdots \\ u(\bm{x}_n)
  \end{bmatrix}.
\end{equation}
For the sake of notational clarity, this work will present the theory only on the reference element $\hatD$ in 1D and refer the reader to \cite{christner2025entropy} for multi-dimensional formulations. 

\subsection{High order discontinuous Galerkin spectral element method (DGSEM)}
\label{sec:linchan_dgsem}

The DGSEM discretization refers to nodal DG discretizations based on the collocation of interpolation and quadrature points at LGL nodes. Utilizing a Lagrange basis $\ell_j(\hat{x})$ and LGL quadrature results in a diagonal mass matrix whose entries are LGL quadrature weights. The mass, differentiation, weighted differentiation, and face extrapolation matrices can then be defined as
\begin{equation}
  \tM =
  \begin{bmatrix}
    w_1 & & \\
    & \ddots & \\
    & & w_{N+1}
  \end{bmatrix},
  \qquad
  \tD_{ij}
  = \left.\frac{\diff{\ell_j}}{\diff{\hat{x}}}\right|_{\hat{x} = \hat{x}_i},
\qquad 
  \tQ = \tM \tD,
\qquad
  \tE =
  \begin{bmatrix}
    1 & 0 & \cdots & 0 & 0 \\
    0 & 0 & \cdots & 0 & 1
  \end{bmatrix},
  \label{eq:linchan_1d_boundary}
\end{equation}
where $\{w_i\}_{i=1}^{N+1}$ are the LGL quadrature weights. A weak formulation DGSEM discretization on the reference element is then given by
\begin{equation}
  \tM \frac{\diff{\tu}}{\diff{t}}
    + \fnt{r}^H_{\rm vol}(\fnt{u})
    + \tE^T \bm{f}^{*}\LRp{\tu_f, \tu_f^+, n}
  = \tzero,
\qquad \fnt{r}^H_{\rm vol}(\fnt{u}) = -\fnt{Q}^T \bm{f}(\fnt{u}),  \qquad \tu_f = \tE\tu, 
\label{eq:high_order}
\end{equation}
where $\fnt{r}^H_{\rm vol}(\fnt{u})$ denotes the ``high order'' weak form volume contribution, $\tu_f$ denotes the face values of the solution, $\tu_f^+$ denotes the exterior interface value from a neighboring element, and $n$ is the outward unit normal vector (with $n = \pm 1$ in 1D). 

\subsection{A low order semi-discretely entropy stable discretization}
\label{sec:linchan_low_order}

We next introduce a ``compatible'' low-order discretization that is semi-discrete entropy stable. 
The construction of the compatible low order discretization on LGL nodes follows the algebraic flux correction approaches in \cite{guermond2016invariant, guermond2019invariant, kuzmin2020algebraic, kuzmin2022limiter, pazner2021sparse, rueda2022subcell}. Due to the algebraic nature of this construction, the use of dense high order discretization matrices $\fnt{Q}$ results in an overly dissipative low-order scheme \cite{pazner2021sparse}. To avoid over-dissipation as the polynomial degree $N$ increases, we employ a sparsified low-order operator $\fnt{Q}^L$ defined on LGL nodes \cite{pazner2021sparse, rueda2022subcell}, which can be derived by integrating the piecewise linear basis over subcells. 
\begin{equation}
  \fnt{Q}^{L} = 
  \frac{1}{2}\begin{bmatrix}
    -1 & 1 & & & \\
    -1 & 0 & 1 & & \\
    & -1 & 0 & 1 & \\
    & & \ddots & \ddots & \ddots
  \end{bmatrix},
  \label{eq:linchan_sparse_Q}
\end{equation}
Then the low-order discretization can be written following \cite{rueda2022subcell, christner2025entropy}:
\begin{equation}
  \tM \frac{\diff{\tu}}{\diff{t}} + 
  \fnt{r}^L_{\rm vol}(\fnt{u})
    + \tE^T \bm{f}^{*}\LRp{\tu_f, \tu_f^+, n}
  = \tzero,
\qquad \LRp{\fnt{r}^L_{\rm vol}(\fnt{u})}_i = \sum_{j=1}^{N+1} \bm{f}^*\LRp{\fnt{u}_i, \fnt{u}_j, \fnt{n}_{ij}}\LRb{\hat{\fnt{n}}_{ij}},
\label{eq:low_order}
\end{equation}
where $\fnt{n}_{ij}$ is an algebraic normal vector constructed from the discretization matrix following \cite{guermond2016invariant, guermond2019invariant}
\[
\fnt{n}_{ij} = \begin{cases}
\frac{\hat{\fnt{n}}_{ij}}{\LRb{\hat{\fnt{n}}_{ij}}} & \hat{\fnt{n}}_{ij} \neq 0\\
0 & \text{otherwise}
\end{cases}, 
\qquad
\hat{\fnt{n}}_{ij} = \fnt{Q}^L_{ij} - \fnt{Q}^L_{ji}.
\]
In $d$ dimensions, $\hat{\fnt{n}}_{ij}$ is a $d$-dimensional vector formed by concatenating entries of low order differentiation matrices along each coordinate direction \cite{christner2025entropy}. We note that, for the central flux $\fnt{f}^*(\bm{u}_L, \bm{u}_R, n) = \avg{\bm{f}(\bm{u})}\bm{n}$, one can show that $\fnt{r}^L_{\rm vol}(\fnt{u}) = -\LRp{\fnt{Q}^L}^T\bm{f}(\fnt{u})$ and \eqref{eq:low_order} recovers a sparse low order version of the weak formulation  \cite{gassner2016split}. If $\bm{f}^*(\bm{u}_L, \bm{u}_R, n)$ is taken to be the local Lax-Friedrichs flux, then this recovers graph viscosity discretizations used in \cite{guermond2016invariant, guermond2019invariant, lin2023high}. However,  $\bm{f}^*$ can be taken to be any consistent entropy stable numerical flux \cite{christner2025entropy}. 

We note that such methods are also often positivity or invariant-domain preserving when combined with appropriate time discretizations. In this work, positivity is instead enforced using Zhang-Shu limiting and the optimization-based cell-average limiter described in Section~\ref{sec:positivity}. 

\subsection{Entropy correction via limiting (ECL)}

To enforce a cell entropy inequality, we blend together the high order formulation \eqref{eq:high_order} and low order formulation \eqref{eq:low_order} to enforce the entropy identity \eqref{eq:entropy_identity}. Let $\alpha$ be an element-constant blending factor; then, our formulation is 
\[
  \tM \frac{\diff{\tu}}{\diff{t}}
    + \fnt{r}^\alpha_{\rm vol}(\fnt{u})
    + \tE^T \bm{f}^{*}\LRp{\tu_f, \tu_f^+, n}
  = \tzero,
\qquad \fnt{r}^\alpha_{\rm vol}(\fnt{u}) = (1-\alpha) \fnt{r}^H_{\rm vol}(\fnt{u}) + \alpha \fnt{r}^L_{\rm vol}(\fnt{u}). 
\]
It was shown in \cite{hennemann2021provably} that any such blending preserves conservation. We choose $\alpha$ such that a discrete version of \eqref{eq:entropy_identity} holds
\[
\bm{v}(\fnt{u})^T\fnt{r}^\alpha_{\rm vol}(\fnt{u}) + \psi(\fnt{u}_{N+1}) - \psi(\fnt{u}_1) \geq 0, 
\]
where $\bm{v}(\fnt{u})$ denotes the entropy variables evaluated at the LGL nodes. This is equivalent to enforcing 
\[
\alpha \geq \begin{cases}
\frac{-\min(0, \delta(\fnt{u}))}{\bm{v}(\fnt{u})^T\LRp{\fnt{r}^L_{\rm vol} - \fnt{r}^H_{\rm vol}}} & \delta(\fnt{u}) < 0 \\ 
0 & \text{otherwise}\\
\end{cases}, 
\qquad 
\delta(\fnt{u}) = \bm{v}(\fnt{u})^T\fnt{r}^H_{\rm vol} + \psi(\fnt{u}_{N+1}) - \psi(\fnt{u}_1)
\]
where $\bm{v}(\fnt{u})^T\LRp{\fnt{r}^L_{\rm vol} - \fnt{r}^H_{\rm vol}}$ represents the entropy dissipation introduced by blending in the low order method and $\min(0, \delta(\fnt{u}))$ is a measure of the violation of \eqref{eq:entropy_identity} for the high order formulation. Estimates in \cite{chan2025entropyAV, van2026choice, christner2025entropy, liu2026limiter} suggest that the blending factor is very small $O(h^{2N-1})$ (corresponding to the accuracy of LGL quadrature) for sufficiently regular solutions. 

\subsection{Entropy correction via artificial viscosity (ECAV)}
\label{sec:ecav}

An alternative approach to enforcing a cell entropy inequality is the entropy correction artificial viscosity (ECAV) of \cite{chan2025entropyAV}. Instead of blending with a low order discretization, ECAV adds an artificial viscosity to the high order DG formulation \eqref{eq:high_order}, with the smallest coefficient that enforces the entropy identity \eqref{eq:entropy_identity}. We consider the viscous regularization
\begin{equation}
\pd{\bm{u}}{t} + \pd{\bm{f}(\bm{u})}{x} = \pd{}{x}  \LRp{\epsilon(\bm{u}_h) \pd{\bm{u}}{\bm{v}} \pd{\bm{v}}{x}},
\label{eq:ecav_regularization}
\end{equation}
where $\epsilon \geq 0$ is constant on each element and $\pd{\bm{u}}{\bm{v}}$ is symmetric positive definite by the convexity of $S(\bm{u})$. The viscous term is discretized using a DG discretization in terms of the $L^2$ projection of the entropy variables \cite{chan2025entropyAV, van2026choice} 
\begin{equation}
\bm{v}_h = \Pi_N \bm{v}(\bm{u}_h), 
\label{eq:entropy_projection}
\end{equation}
where for LGL collocation, $\bm{v}_h$ reduces to the LGL nodal interpolant of the entropy variables. Testing the viscous contribution with $\bm{v}_h$ yields the entropy dissipation $\epsilon(\bm{u}_h) \LRp{\pd{\bm{u}}{\bm{v}} \bm{\Theta}, \bm{\Theta}}_{D} \geq 0$, where $\bm{\Theta}$ is the DG approximation of $\pd{\bm{v}_h}{x}$ and $(\cdot, \cdot)_{D}$ denotes the $L^2$ inner product over some element $D$ approximated by quadrature. Since this dissipation is localizable to each element, the entropy identity \eqref{eq:entropy_identity} can be enforced on each element by choosing
\begin{equation}
\epsilon(\bm{u}_h) = \frac{-\min\LRp{0, \delta}}{\LRp{\pd{\bm{u}}{\bm{v}} \bm{\Theta}, \bm{\Theta}}_{D}},
\qquad
\delta(\bm{u}_h) = \LRp{-\bm{f}(\bm{u}_h), \pd{\bm{v}_h}{x}}_{D} + \LRa{\psi(\tilde{\bm{u}})n, 1}_{\partial D},
\label{eq:ecav_coefficient}
\end{equation}
where $\delta_k$ is the volume entropy residual, i.e., a discrete version of the left-hand side of \eqref{eq:entropy_identity}, and $\tilde{\bm{u}} = \bm{u}(\bm{v}_h)$ is the ``entropy projection'', or the conservative variables evaluated using the projected entropy variables \eqref{eq:entropy_projection}. To avoid dividing by small numbers when $\bm{u}_h$ is nearly constant on an element, ratios $a/b$ in \eqref{eq:ecav_coefficient} are evaluated as $ab/(\delta + b^2)$ with $\delta = 10^{-14}$ \cite{chan2025entropyAV}. The resulting method satisfies a semi-discrete cell entropy inequality \cite{chan2025entropyAV}. Unlike ECL, ECAV does not require a compatible low order subcell discretization, and we apply it to collocation DG discretizations on both LGL and Gauss--Legendre (GL) nodes in Section~\ref{sec:tgv}.

\subsubsection{Magnitude of the ECAV coefficient}
The magnitude of the entropy residual $\delta(\bm{u}_h)$ was analyzed in \cite{van2026choice}. Under exact integration, $|\delta(\bm{u}_h)| = O(h^{2N+2+d})$ \cite{chan2025entropyAV}, where $h$ is the mesh size and $d$ is the spatial dimension, which suggests that $\epsilon(\bm{u}_h) \lesssim O(h^{2N+2})$ for sufficiently regular solutions \cite{van2026choice}. When the integrals in \eqref{eq:ecav_coefficient} are approximated by quadrature, the quadrature error remains of the same order as $\delta$ provided that the quadrature is sufficiently accurate, e.g., a volume quadrature exact for polynomials of degree $2N+1$ \cite{van2026choice, chan2025entropyAV}. The quadrature does not affect the entropy inequality, which holds independently of the quadrature rule, but it does affect the magnitude of $\epsilon$ \cite{van2026choice}. This has implications for the choice of nodes in a collocation DG discretization. 

Suppose the volume and surface quadratures are exact for polynomials of degree $M_{\rm vol}$ and $M_{\rm surf}$, respectively. Under sufficient regularity, the quadrature errors in the volume and surface integrals of $\delta(\bm{u}_h)$ are then $O(h^{M_{\rm vol}+1+d})$ and $O(h^{M_{\rm surf}+d})$. Thus, the quadrature error is of the same order as $\delta(\bm{u}_h)$ if $M_{\rm vol} \geq 2N+1$ and $M_{\rm surf} \geq 2N+2$ \cite{chan2025entropyAV}. The $(N+1)$-point LGL quadrature has $M_{\rm vol} = M_{\rm surf} = 2N-1$, which gives volume and surface quadrature errors of $O(h^{2N+d})$ and $O(h^{2N-1+d})$. These are larger than $\delta(\bm{u}_h)$, so the quadrature error may dominate $\delta$ and result in a larger magnitude artificial viscosity. In contrast, the $(N+1)$-point GL quadrature has $M_{\rm vol} = M_{\rm surf} = 2N+1$, which gives a volume quadrature error of $O(h^{2N+2+d})$ and a surface quadrature error of $O(h^{2N+1+d})$, which are closer to the magnitude of $\delta(\bm{u}_h)$ under exact integration. We therefore expect ECAV to be less dissipative on GL nodes than on LGL nodes, which is consistent with the results in Section~\ref{sec:tgv-gl}.

\subsection{Positivity-preserving limiting}
\label{sec:positivity}

To keep the density and internal energy positive, we apply a positivity-preserving limiter with floors $\varepsilon = 10^{-8}$ at every Runge--Kutta stage. The Zhang--Shu local limiter \cite{zhang2010positivity} scales the nodal values of each element towards the cell average, which enforces positivity at every node provided that the cell average itself is admissible. Admissible cell averages for standard DG schemes are typically guaranteed under a sufficient CFL condition for SSPRK time integrators. However, since admissible cell averages are not guaranteed for the numerical schemes and time-stepping methods considered here, the Liu--Zhang global limiter \cite{liu2026gas, liu2026efficient} is applied first whenever a cell average violates one of the bounds. Let $\bar{\bm{u}}_h$ denote the piecewise constant function of the cell averages of the DG solution $\bm{u}_h$, i.e., $\bar{\bm{u}}_h|_K = \frac{1}{|K|}\int_K \bm{u}_h$ on each element $K$. The global limiter replaces $\bar{\bm{u}}_h$ by the closest piecewise constant function that satisfies global conservation and is admissible on every element $K$, i.e., the solution of the convex optimization problem
\begin{equation}
\min_{\bm{X}_h} \, \|\bm{X}_h - \bar{\bm{u}}_h\|_{L^2(\Omega)}^2
\quad \text{subject to} \quad
\int_\Omega \bm{X}_h = \int_\Omega \bm{u}_h
\quad \text{and} \quad
\bm{X}_h|_K \in G_\varepsilon \ \ \forall K,
\label{eq:liu-zhang}
\end{equation}
where the minimization is over piecewise constant functions $\bm{X}_h$ and $G_\varepsilon = \{\bm{u} : \rho \geq \varepsilon, \ \rho e \geq \varepsilon\}$ is the convex admissible set of positive density and internal energy density with $\varepsilon = 10^{-8}$. To improve robustness for unstructured meshes, we use a reformulation of \eqref{eq:liu-zhang} introduced in \cite{lee2026optimization}, which solves for weighted cell averages $\tilde{\fnt{x}}_j \approx \sqrt{|K_j|}\bar{\fnt{u}}_j$, where we introduce the cell average on the $j$th element $\bar{\fnt{u}}_j = \LRl{\bar{\bm{u}}_h}_{K_j}$ and cell volume $|K_j|$ for $j = 1, \ldots, N_e$ where $N_e$ is the number of elements. Then, \eqref{eq:liu-zhang} can be reformulated as follows:
\begin{equation}
\begin{aligned}
&\min_{\tilde{\fnt{x}}_1, \ldots, \tilde{\fnt{x}}_n} \, \sum_{j=1}^{N_e} \nor{\tilde{\fnt{x}}_j - \sqrt{|K_j|}\bar{\fnt{u}}_j}_2^2 \\
&\text{subject to} \quad
\sum_{j=1}^{N_e} \sqrt{|K_j|} \tilde{\fnt{x}}_j = \sum_{j=1}^{N_e} |K_j| \bar{\fnt{u}}_j, 
\quad \text{and} \quad
\frac{\tilde{\fnt{x}}_j}{\sqrt{|K_j|}} \in G_\varepsilon, \ \ j = 1, \ldots, N_e.
\end{aligned}
\label{eq:liu-zhang-matrix}
\end{equation}
The reformulation \eqref{eq:liu-zhang-matrix} is equivalent to \eqref{eq:liu-zhang} but solves for admissible cell averages scaled by $\sqrt{|K_j|}$. Both formulations are typically solved using an efficient Davis--Yin splitting following \cite{liu2026gas}; however, unlike the original formulation \eqref{eq:liu-zhang}, \eqref{eq:liu-zhang-matrix} typically requires only a few iterations to converge even on highly non-uniform meshes. 

\section{Numerical Experiments}
The ECL and ECAV approaches have been implemented using the Trixi.jl framework \cite{ranocha2022adaptive, ranocha2023efficient}. For ECAV, the artificial viscosity term is discretized using a local discontinuous Galerkin (LDG) method \cite{chan2025entropyAV}, which yields a worst-case $O(h)$ upper bound on the ECAV coefficient $\epsilon(\bm{u}_h)$ \cite{van2026choice}. In practice, however, the difference between the two discretizations is often not significant.

\subsection{Supersonic cylinder}
\label{sec:cylinder}

We begin by considering a supersonic cylinder \cite{guermond2018second} at different freestream Mach numbers, comparing ECL and EC flux differencing.
The flow is initialized with the uniform freestream state
\begin{equation}
\rho(x, y, 0) = 1.4, \qquad v_x(x, y, 0) = \mathrm{Ma}, \qquad v_y(x, y, 0) = 0, \qquad p(x, y, 0) = 1.
\label{eq:cylinder-ic}
\end{equation}
Inflow boundary conditions were imposed on the left boundary, and characteristic upwind outflow boundary conditions (with the exterior state equal to the freestream) were imposed on the right. Reflective wall boundary conditions were imposed on the top and bottom boundaries. 

All simulations use a DGSEM discretization of polynomial degree $N=3$ with the local Lax--Friedrichs (LLF) flux as the interface flux. The ECL approach uses a standard DGSEM method \eqref{eq:high_order} for the high order
discretization and the LLF flux for the entropy stable low order discretization \eqref{eq:low_order}. Flux differencing uses the two-point entropy conservative, kinetic energy preserving, and pressure equilibrium preserving flux of Ranocha \cite{ranocha2018comparison, ranocha2021preventing}.
The positivity-preserving limiter described in Section~\ref{sec:positivity} is applied at every Runge--Kutta stage of the adaptive time integrator \texttt{RDPK3SpFSAL35}. The simulations
were run until final time $T = 10$ with initial $\Delta t = 10^{-5}$, absolute tolerance $10^{-4}$, and relative tolerance $10^{-3}$. 
Table~\ref{tab:cylinder-limiter} reports the runtime statistics for the supersonic cylinder at different freestream Mach numbers.

\begin{figure}[p]
\centering
\begin{subfigure}[b]{8.0cm}
\centering
\includegraphics[width=\linewidth]{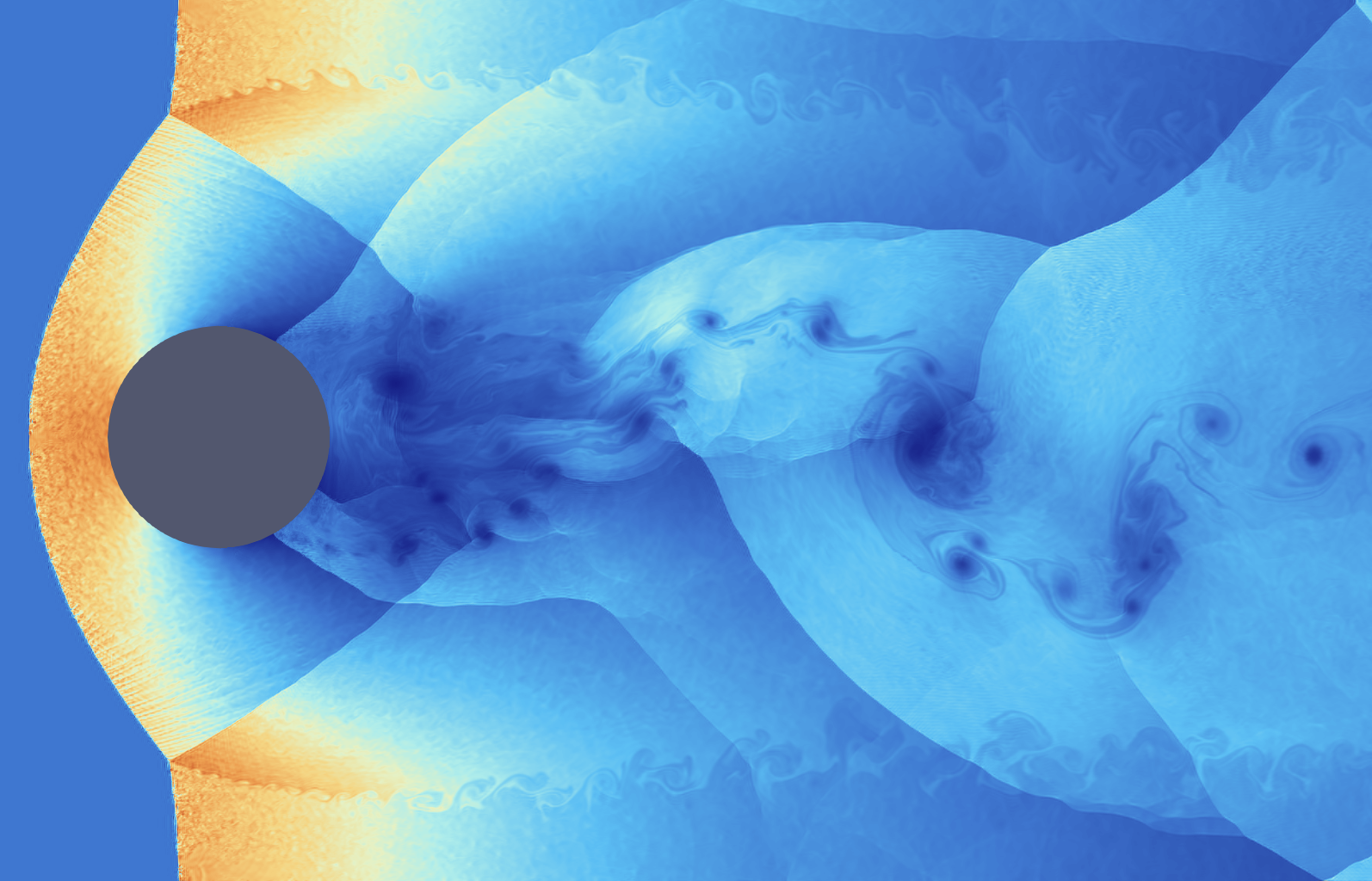}
\caption{Flux differencing, $\mathrm{Ma}=3$}
\label{fig:cylinder-mach3-fluxdiff}
\end{subfigure}\hspace{2mm}
\begin{subfigure}[b]{8.0cm}
\centering
\includegraphics[width=\linewidth]{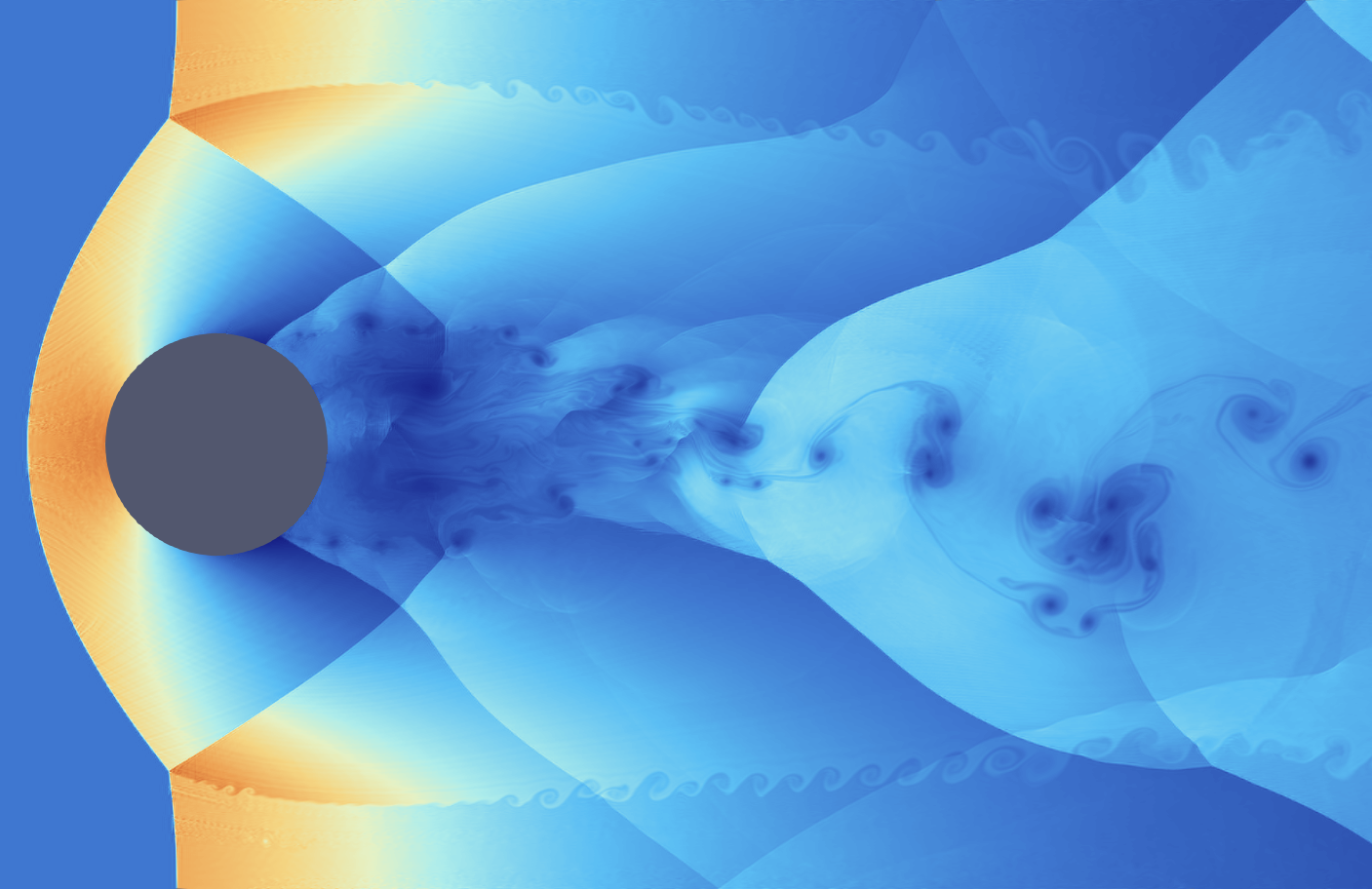}
\caption{ECL, $\mathrm{Ma}=3$}
\label{fig:cylinder-mach3-ecl}
\end{subfigure}

\vspace{0.5em}
\begin{subfigure}[b]{8.0cm}
\centering
\includegraphics[width=\linewidth]{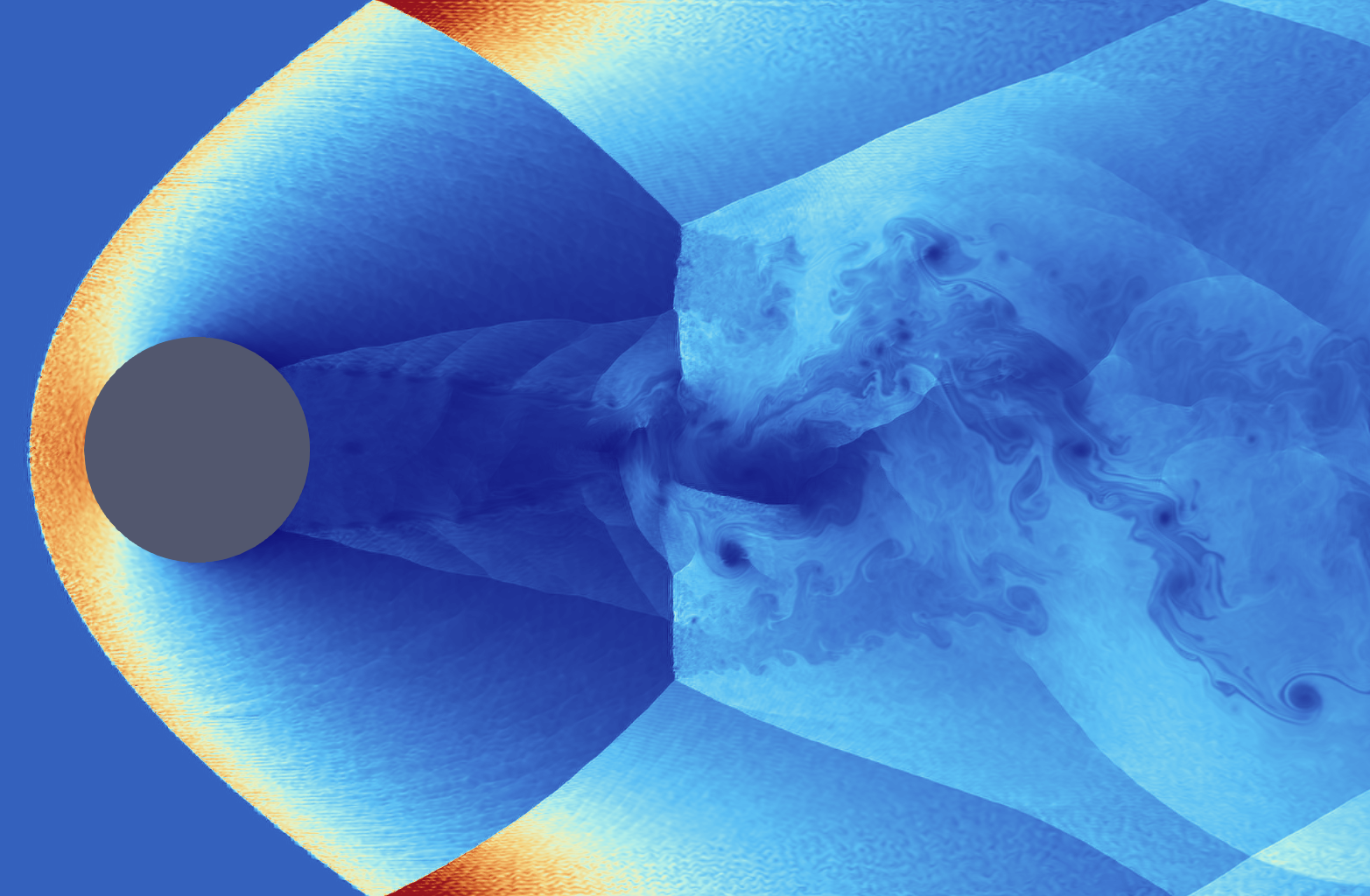}
\caption{Flux differencing, $\mathrm{Ma}=5$}
\label{fig:cylinder-mach5-fluxdiff}
\end{subfigure}\hspace{2mm}
\begin{subfigure}[b]{8.0cm}
\centering
\includegraphics[width=\linewidth]{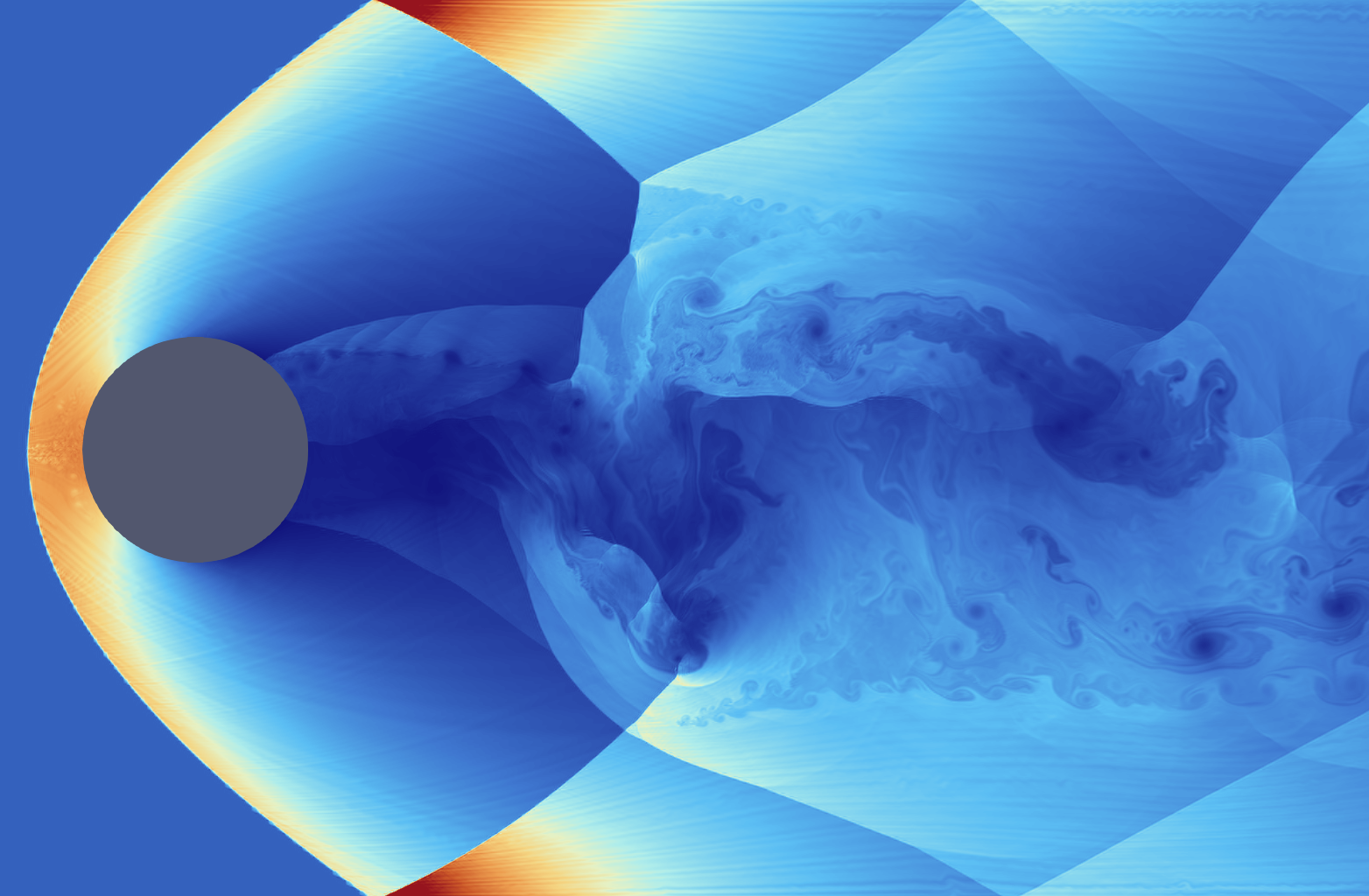}
\caption{ECL, $\mathrm{Ma}=5$}
\label{fig:cylinder-mach5-ecl}
\end{subfigure}

\vspace{0.5em}
\begin{subfigure}[b]{8.0cm}
\centering
\includegraphics[width=\linewidth]{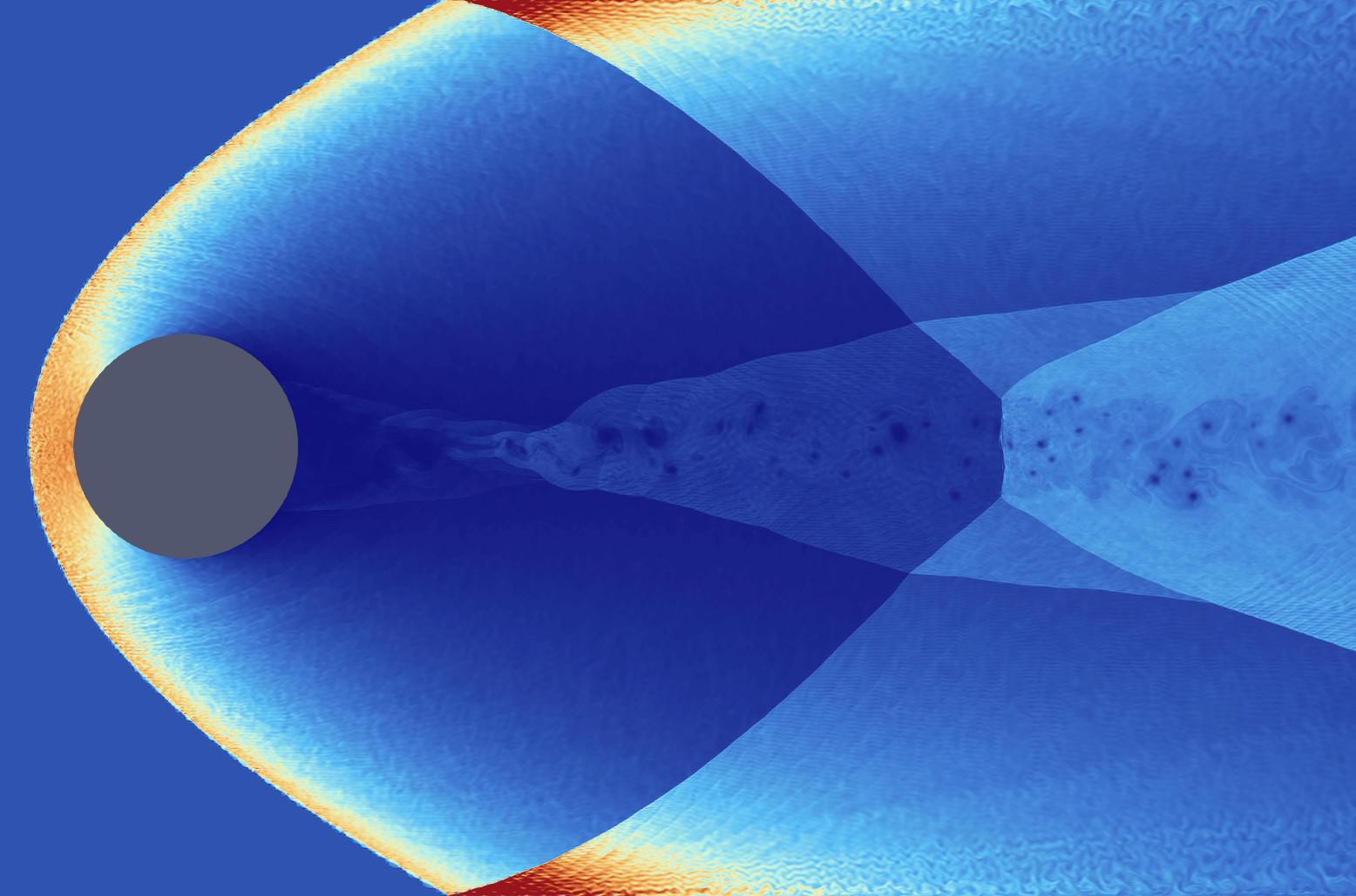}
\caption{Flux differencing, $\mathrm{Ma}=15$}
\label{fig:cylinder-mach15-fluxdiff}
\end{subfigure}\hspace{2mm}
\begin{subfigure}[b]{8.0cm}
\centering
\includegraphics[width=\linewidth]{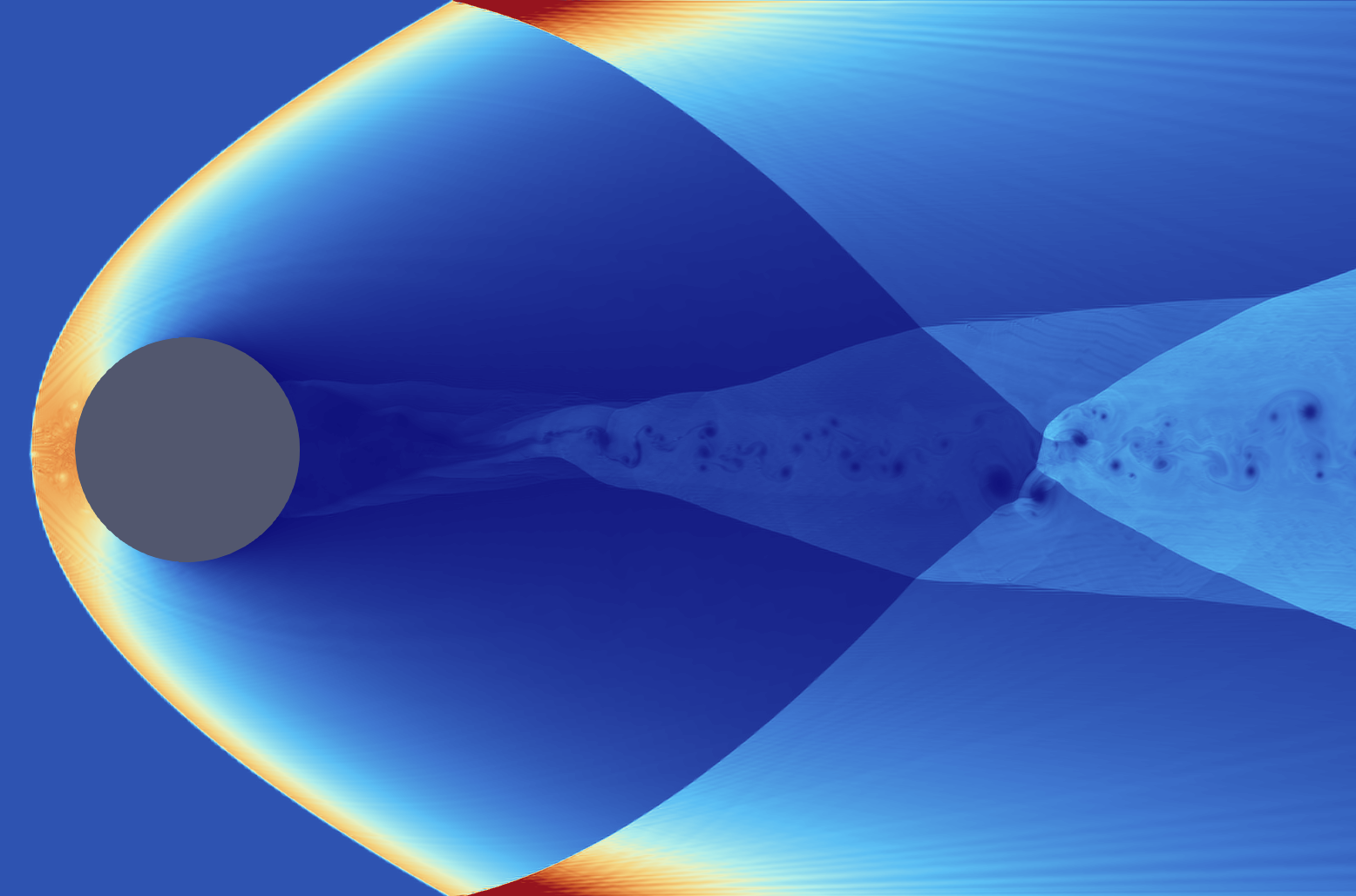}
\caption{ECL, $\mathrm{Ma}=15$}
\label{fig:cylinder-mach15-ecl}
\end{subfigure}
\caption{Density at final time $T=10$ for the supersonic cylinder at $\mathrm{Ma}=3$, $5$, and $15$, computed with a degree $N=3$ DGSEM discretization. Left: flux differencing with the entropy conservative Ranocha flux. Right: ECL.}
\label{fig:cylinder-comparison}
\end{figure}

We first note that the Liu--Zhang limiter is activated only infrequently. For $\mathrm{Ma} \leq 5$, it is triggered in at most $0.04\%$ of the accepted time steps, and even at the highest Mach numbers the activation rate does not exceed $3\%$. Table~\ref{tab:cylinder-limiter} also reports the number of Davis--Yin iterations required per limiter activation. For both flux differencing and ECL, the median number of iterations is at most three for all Mach numbers. However, for flux differencing at $\mathrm{Ma}=10$ and $15$, a small number of activations reach the maximum of 500 iterations. Although the limiter is activated only rarely, it remains necessary for long-time simulations of the supersonic cylinder. The number of time steps taken by the two methods is comparable, but that of the flux differencing approach 
is much greater at higher Mach numbers. In Figure~\ref{fig:cylinder-comparison}, 
we show the density at final time $T = 10$ for the two methods at $\mathrm{Ma} = 3$, $5$, and $15$. Compared to the ECL approach, flux differencing produces more noise and oscillations near the bow shock. Both methods appear to resolve the small-scale features of the turbulent wake equally well.

\begin{figure}[!tb]
\centering
\captionsetup[subfigure]{skip=1pt}
\captionsetup{skip=4pt}
\begin{subfigure}[b]{0.48\textwidth}
\centering
\includegraphics[width=\linewidth]{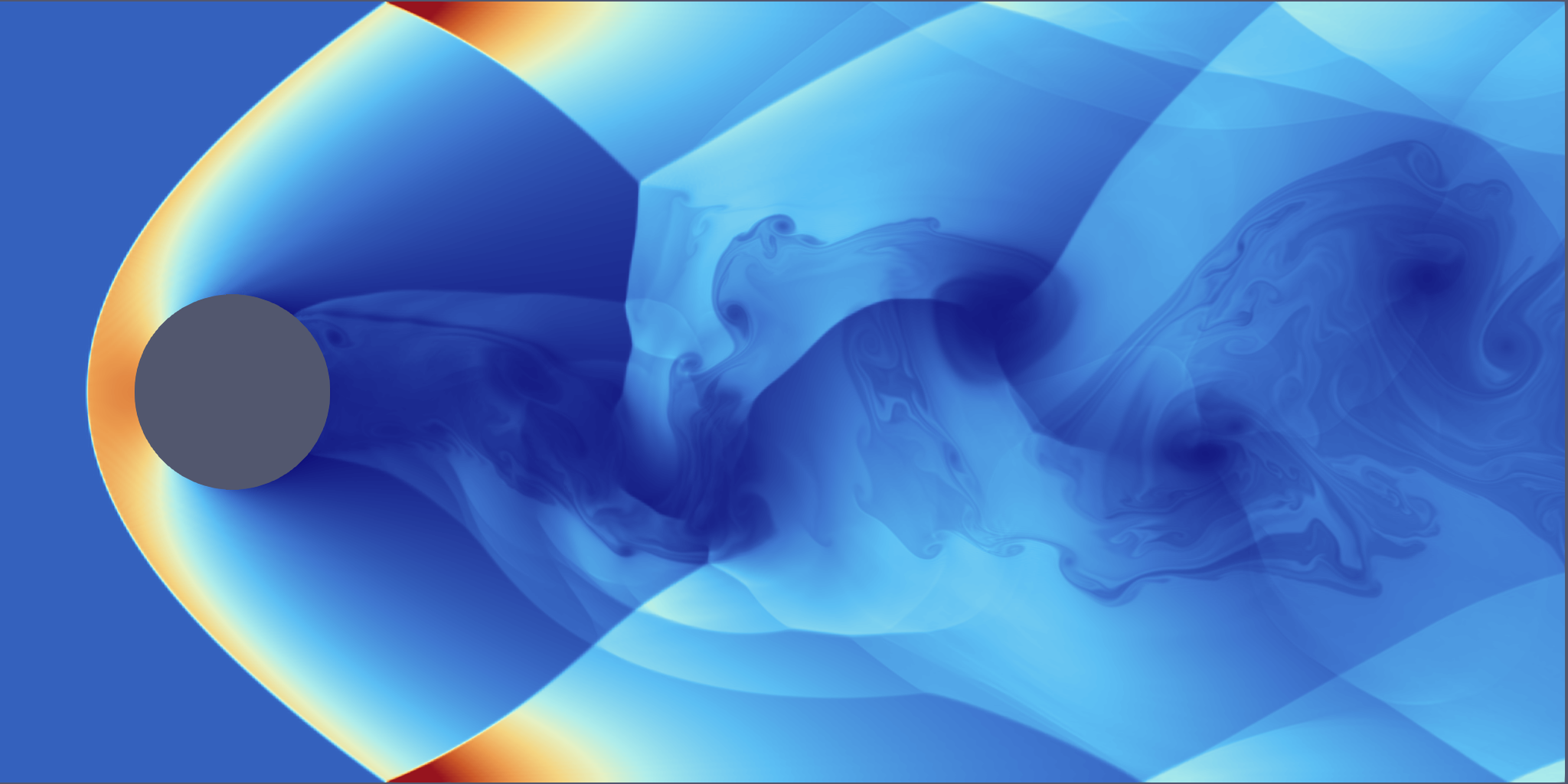}
\caption{Density, shock capturing}
\label{fig:cylinder-mach5-sc}
\end{subfigure}\hspace{1mm}
\begin{subfigure}[b]{0.48\textwidth}
\centering
\includegraphics[width=\linewidth]{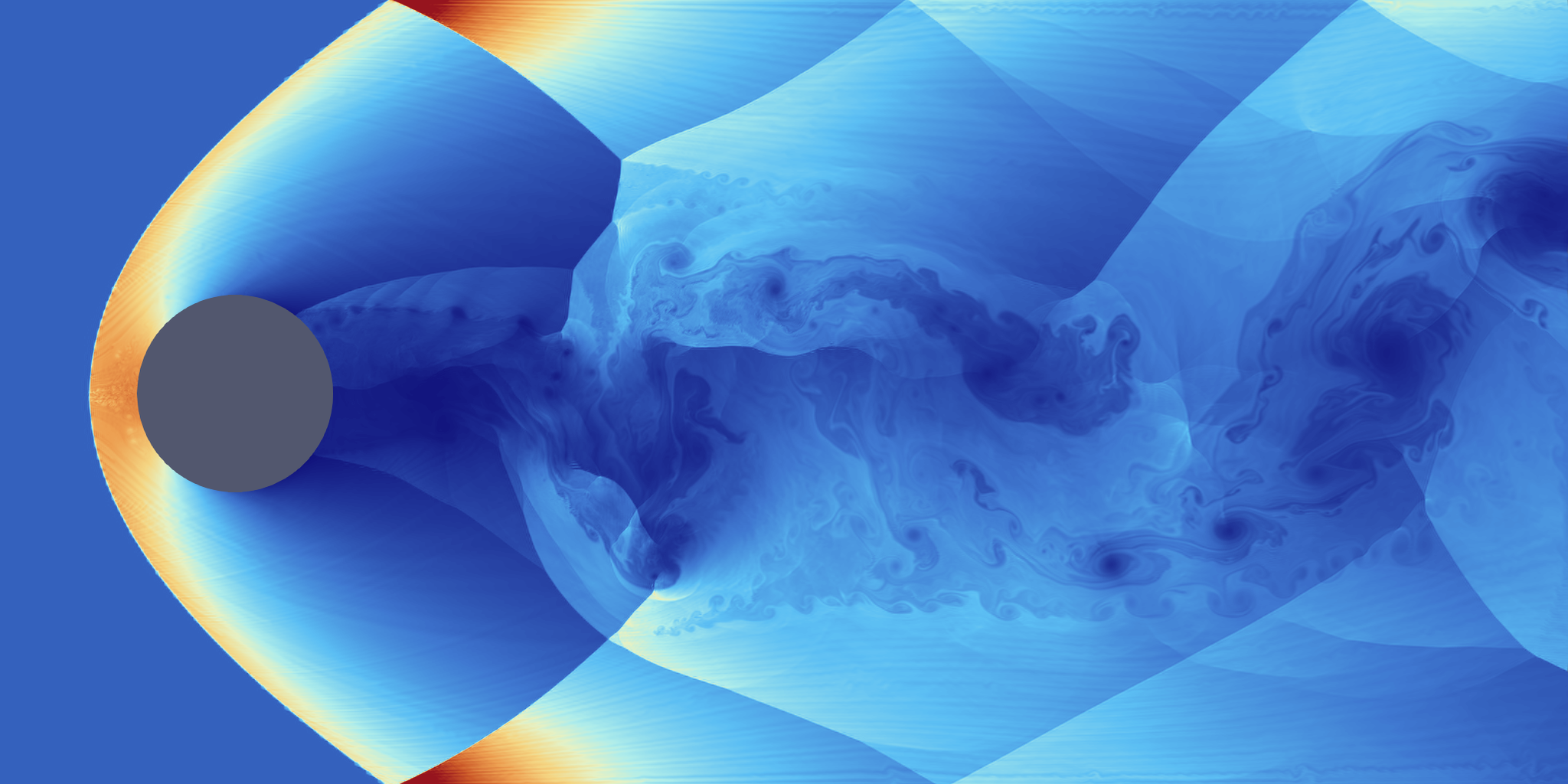}
\caption{Density, ECL}
\label{fig:cylinder-mach5-ecl-cropped}
\end{subfigure}

\vspace{0.1em}
\begin{subfigure}[b]{0.48\textwidth}
\centering
\includegraphics[width=\linewidth]{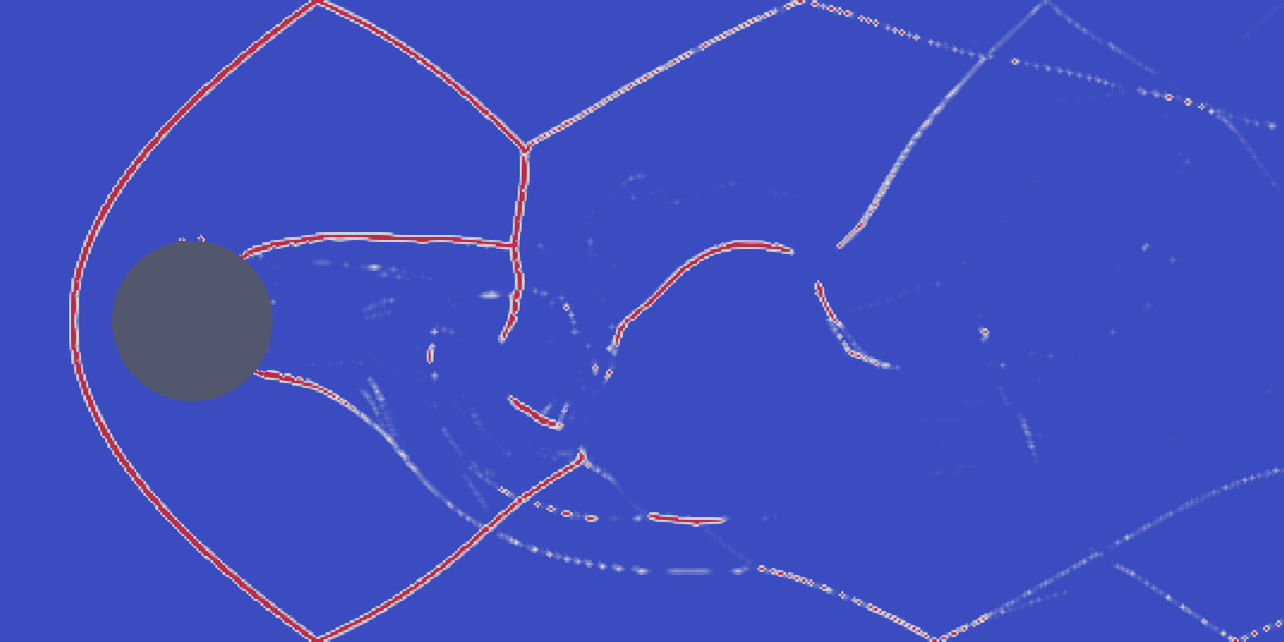}
\caption{Blending factor $\alpha$, shock capturing}
\label{fig:cylinder-mach5-sc-indicator}
\end{subfigure}\hspace{1mm}
\begin{subfigure}[b]{0.48\textwidth}
\centering
\includegraphics[width=\linewidth]{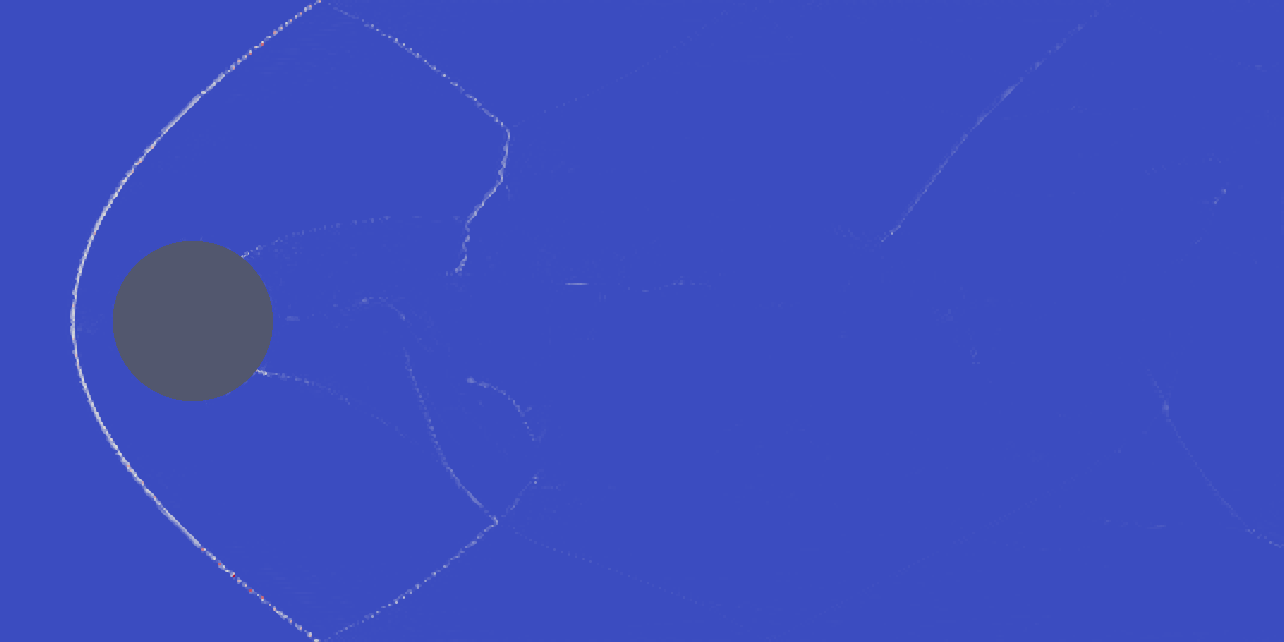}
\caption{Blending factor $\alpha$, ECL}
\label{fig:cylinder-mach5-ecl-indicator}
\end{subfigure}

\vspace{0.1em}
\includegraphics[width=0.3\textwidth]{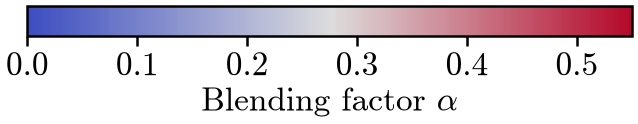}
\caption{Supersonic cylinder at $\mathrm{Ma}=5$ at final time $T=10$, computed with a degree $N=3$ DGSEM discretization. Top: density. Bottom: element-wise blending factor $\alpha$. Left: shock capturing. Right: ECL.}
\label{fig:cylinder-mach5-sc-ecl}
\end{figure}

We also compare the ECL approach with the subcell shock capturing approach of Hennemann et al.~\cite{hennemann2021provably} at $\mathrm{Ma} = 5$ in Figure~\ref{fig:cylinder-mach5-sc-ecl}. Shock capturing blends a high order flux differencing DG discretization using the entropy conservative Ranocha flux with a first order Lax--Friedrichs finite volume discretization, with element-wise blending factor $\alpha$, i.e., $(1-\alpha)$ times the DG volume integral plus $\alpha$ times the finite volume volume integral. The blending factor is computed using the Hennemann--Gassner shock indicator applied to the product of density and pressure, with $\alpha_{\max} = 0.5$, $\alpha_{\min} = 0.001$, and smoothing of $\alpha$ across neighboring elements \cite{hennemann2021provably}. All other parameters are identical to those of the ECL and flux differencing simulations. Shock capturing results in a cleaner approximation of the solution near the bow shock compared with ECL, but is more diffusive in the turbulent wake region. Figures~\ref{fig:cylinder-mach5-sc-indicator} and~\ref{fig:cylinder-mach5-ecl-indicator} show the corresponding element-wise blending factor $\alpha$ for both methods. Shock capturing applies blending factors close to $\alpha_{\max}$ along the bow shock, the reflected shocks, and the shocklets in the wake, whereas the blending factor of ECL is considerably smaller and is largest near the bow shock.

\begin{table}[!htbp]
\centering
\small
\setlength{\aboverulesep}{0.25ex}\setlength{\belowrulesep}{0.4ex}\renewcommand{\arraystretch}{0.95}
\begin{tabular*}{\textwidth}{@{\extracolsep{\fill}}lrrrrr@{}}
\toprule
 & $\mathrm{Ma}=3$ & $\mathrm{Ma}=5$ & $\mathrm{Ma}=7$ & $\mathrm{Ma}=10$ & $\mathrm{Ma}=15$ \\
\midrule
\multicolumn{6}{@{}l}{\textit{Accepted time steps}} \\
\quad Shock capturing & 44300 & 65181 & 87192 & 123318 & 182829 \\
\quad Flux differencing & 36185 & 57744 & 87998 & 140920 & 266375 \\
\quad ECL & 36037 & 57021 & 90374 & 139747 & 207823 \\
\midrule
\multicolumn{6}{@{}l}{\textit{Liu--Zhang activations}} \\
\quad Shock capturing & 0 & 0 & 2017 & 3384 & 3766 \\
\quad Flux differencing & 5 & 21 & 2236 & 4158 & 4600 \\
\quad ECL & 5 & 1 & 2070 & 2843 & 4221 \\
\midrule
\multicolumn{6}{@{}l}{\textit{Activations / time steps (\%)}} \\
\quad Shock capturing & 0.000 & 0.000 & 2.313 & 2.744 & 2.060 \\
\quad Flux differencing & 0.014 & 0.036 & 2.541 & 2.951 & 1.727 \\
\quad ECL & 0.014 & 0.002 & 2.290 & 2.034 & 2.031 \\
\midrule
\multicolumn{6}{@{}l}{\textit{Davis--Yin iterations per activation, mean}} \\
\quad Flux differencing & 2.80 & 3.00 & 1.35 & 1.83$^\dagger$ & 4.15$^\dagger$ \\
\quad ECL & 3.00 & 3.00 & 1.47 & 1.53 & 1.58 \\
\midrule
\multicolumn{6}{@{}l}{\textit{Davis--Yin iterations per activation, median}} \\
\quad Flux differencing & 3 & 3 & 1 & 1 & 2 \\
\quad ECL & 3 & 3 & 1 & 2 & 2 \\
\bottomrule
\end{tabular*}
\caption{Runtime statistics for the supersonic cylinder: accepted time steps, Liu--Zhang limiter activations, and number of Davis--Yin iterations per Liu--Zhang limiter activation. The activation percentage is the number of Liu--Zhang activations divided by the number of accepted time steps. Values marked with $^\dagger$ include activations for which the Davis--Yin iteration reached the maximum of 500 iterations without converging (3 of 4158 activations at $\mathrm{Ma}=10$ and 21 of 4600 activations at $\mathrm{Ma}=15$).}
\label{tab:cylinder-limiter}
\end{table}

\subsection{Supersonic Taylor--Green vortex}
\label{sec:tgv}

Next, we consider the supersonic Taylor--Green vortex at $\mathrm{Re} = 1600$ and $\mathrm{Ma} = 1.25$ on the periodic domain $\Omega_x = [-\pi, \pi]^3$. Unless stated otherwise, all simulations of the supersonic Taylor--Green vortex are performed using ECAV. In non-dimensional form, the initial velocity $\bm{U} = (u, v, w)^T$, pressure, and density are
\begin{equation}
\begin{aligned}
u(x, y, z, 0) &= \sin x \cos y \cos z, \qquad v(x, y, z, 0) = -\cos x \sin y \cos z, \qquad w(x, y, z, 0) = 0, \\
p(x, y, z, 0) &= p_{\mathrm{ref}} + \frac{1}{16}\left(\cos 2x + \cos 2y\right)\left(\cos 2z + 2\right), \\
\rho(x, y, z, 0) &= \frac{p(x, y, z, 0)}{p_{\mathrm{ref}}},
\end{aligned}
\label{eq:tgv-ic}
\end{equation}
where $p_{\mathrm{ref}} = 1/(\gamma \mathrm{Ma}^2)$ and $\gamma = 1.4$. The initial temperature $\theta = p/\rho$ is therefore uniform and equal to $p_{\mathrm{ref}}$. The dynamic viscosity follows Sutherland's law
\begin{equation}
\mu(\theta) = \mu_{\mathrm{ref}} \left(\frac{\theta}{\theta_{\mathrm{ref}}}\right)^{3/2} \frac{\theta_{\mathrm{ref}} + \theta_s}{\theta + \theta_s}, \qquad \theta_{\mathrm{ref}} = p_{\mathrm{ref}}, \qquad \theta_s = \frac{111.4}{273.15}\,\theta_{\mathrm{ref}},
\label{eq:tgv-sutherland}
\end{equation}
where $\mu_{\mathrm{ref}} = 6.25 \times 10^{-4} = 1/\mathrm{Re}$ and the reference density is $\rho_{\mathrm{ref}} = 1$.

We report the solenoidal component of the viscous dissipation rate, computed as
\begin{equation}
\varepsilon_{\mathrm{sol}} = \frac{1}{\rho_{\mathrm{ref}}(2\pi)^3} \int_{\Omega_x} \mu \, \bm{\omega} \cdot \bm{\omega} \, dx,
\label{eq:tgv-eps-sol}
\end{equation}
where $\bm{\omega} = \nabla \times \bm{U}$ is the vorticity. We also report the dilatational dissipation rate, computed as
\begin{equation}
\varepsilon_{\mathrm{dil}} = \frac{4}{3\rho_{\mathrm{ref}}(2\pi)^3} \int_{\Omega_x} \mu \left(\nabla \cdot \bm{U}\right)^2 dx.
\label{eq:tgv-eps-dil}
\end{equation}
\subsubsection{Legendre--Gauss--Lobatto (LGL) collocation}
\label{sec:tgv-lgl}

\begin{figure}[htbp]
\centering
\captionsetup[subfigure]{skip=2pt}
\begin{subfigure}[b]{0.495\textwidth}
\centering
\includegraphics[width=\linewidth]{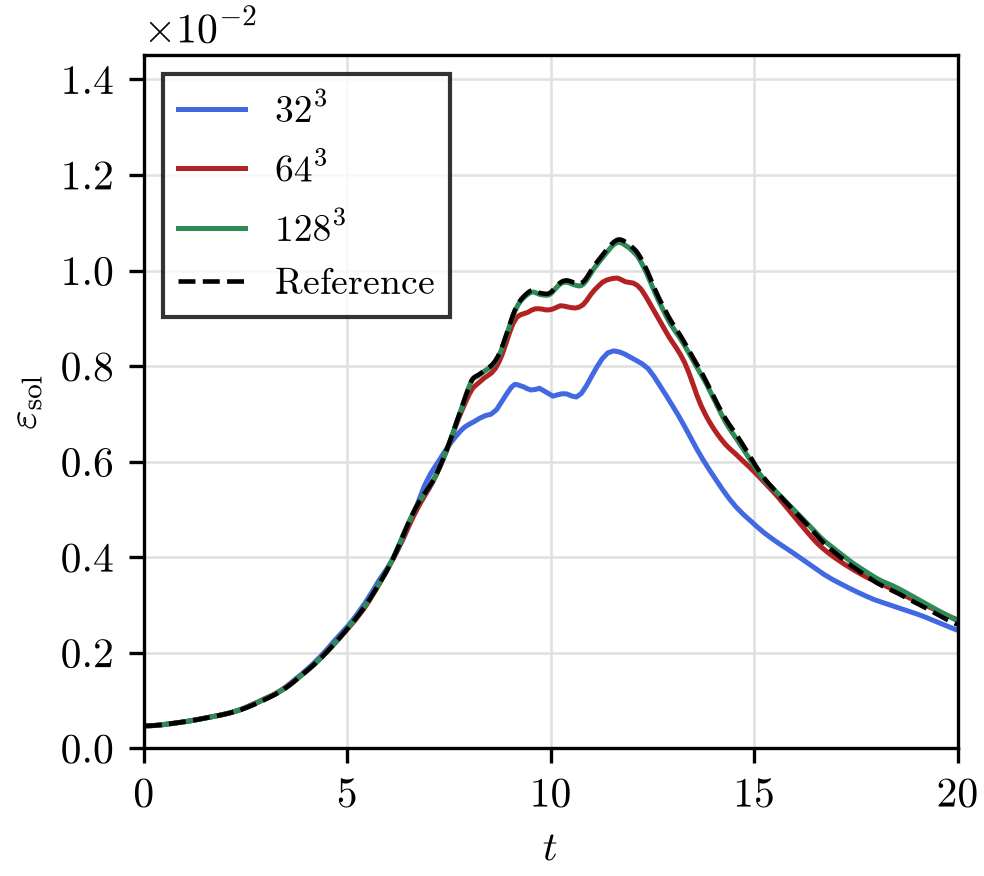}
\caption{Solenoidal dissipation rate $\varepsilon_{\mathrm{sol}}$}
\label{fig:tgv3-tgv37-tgv47-sole-dissipation}
\end{subfigure}\hfill
\begin{subfigure}[b]{0.495\textwidth}
\centering
\includegraphics[width=\linewidth]{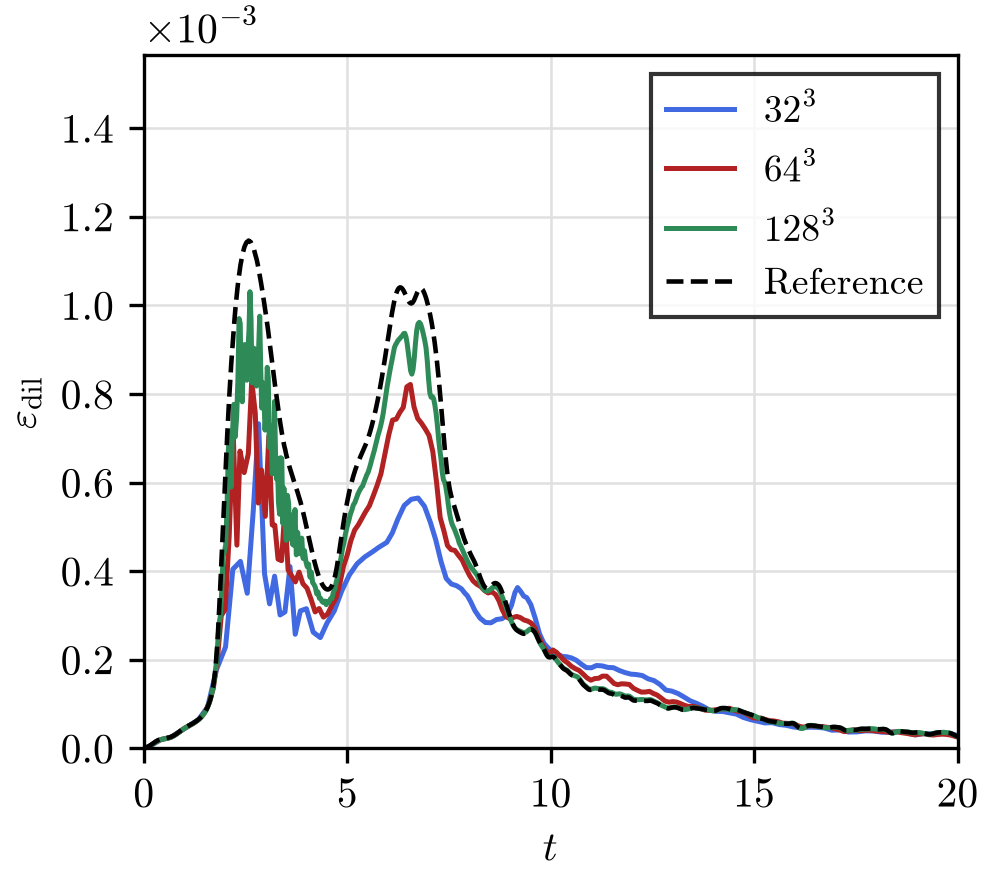}
\caption{Dilatational dissipation rate $\varepsilon_{\mathrm{dil}}$}
\label{fig:tgv3-tgv37-tgv47-dila-dissipation}
\end{subfigure}
\caption{Taylor--Green vortex with LGL nodes using ECAV: mesh refinement with $32^3$, $64^3$, and $128^3$ elements.}
\label{fig:tgv3-tgv37-tgv47}
\end{figure}

Figure~\ref{fig:tgv3-tgv37-tgv47} shows $\varepsilon_{\mathrm{sol}}$ and $\varepsilon_{\mathrm{dil}}$ under mesh refinement from $32^3$ to $128^3$ elements for a collocation DG discretization using LGL nodes with ECAV, which we refer to as the LGL discretization. The solution approaches the reference solution \cite{chapelier2024comparison} as the mesh is refined. On the $32^3$ mesh, both dissipation rates are significantly underpredicted near their peaks, while on the $128^3$ mesh $\varepsilon_{\mathrm{sol}}$ is nearly indistinguishable from the reference. The dilatational dissipation rate is more sensitive to resolution, and its peaks near $t \approx 2.5$ and $t \approx 6.5$ are still slightly underpredicted on the $128^3$ mesh. We note that the reference solution is computed on a $2048^3$ mesh, and that mesh convergence is still not achieved at this resolution. The reference solution should therefore be interpreted as a highly resolved approximation rather than a converged solution.

\begin{figure}[htbp]
\centering
\captionsetup[subfigure]{skip=2pt}
\begin{subfigure}[b]{0.495\textwidth}
\centering
\includegraphics[width=\linewidth]{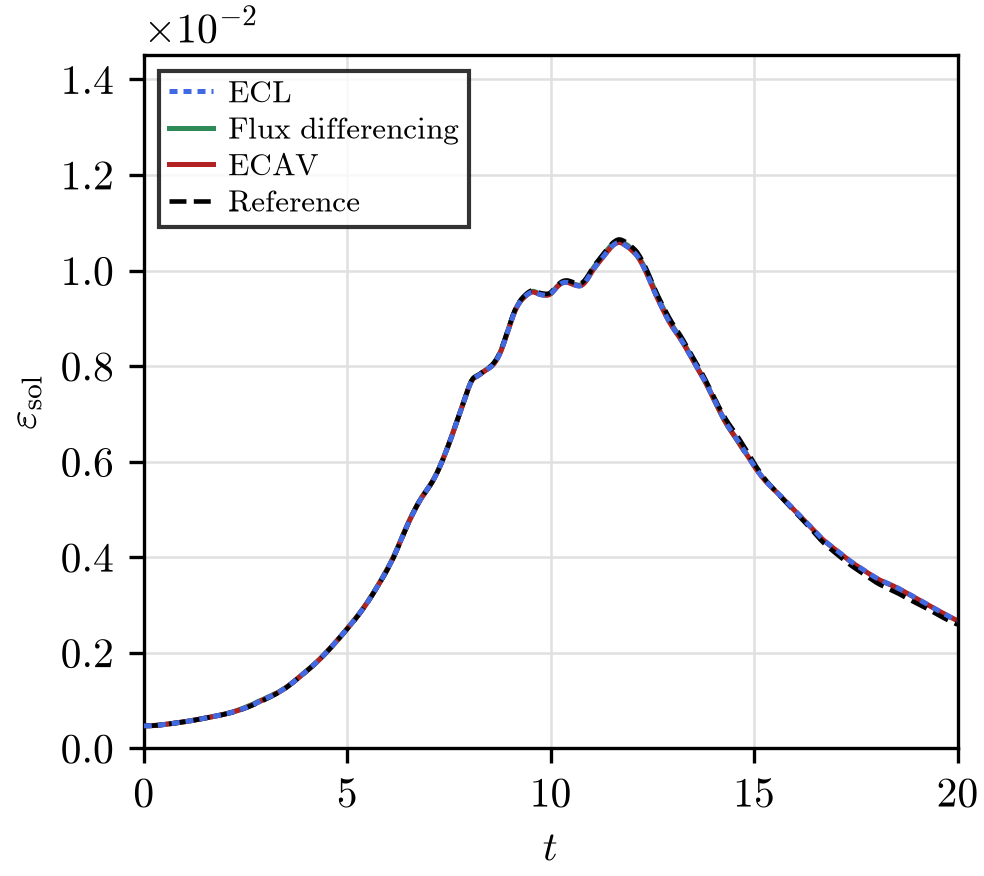}
\caption{Solenoidal dissipation rate $\varepsilon_{\mathrm{sol}}$}
\label{fig:tgv-methods-sole-dissipation}
\end{subfigure}\hfill
\begin{subfigure}[b]{0.495\textwidth}
\centering
\includegraphics[width=\linewidth]{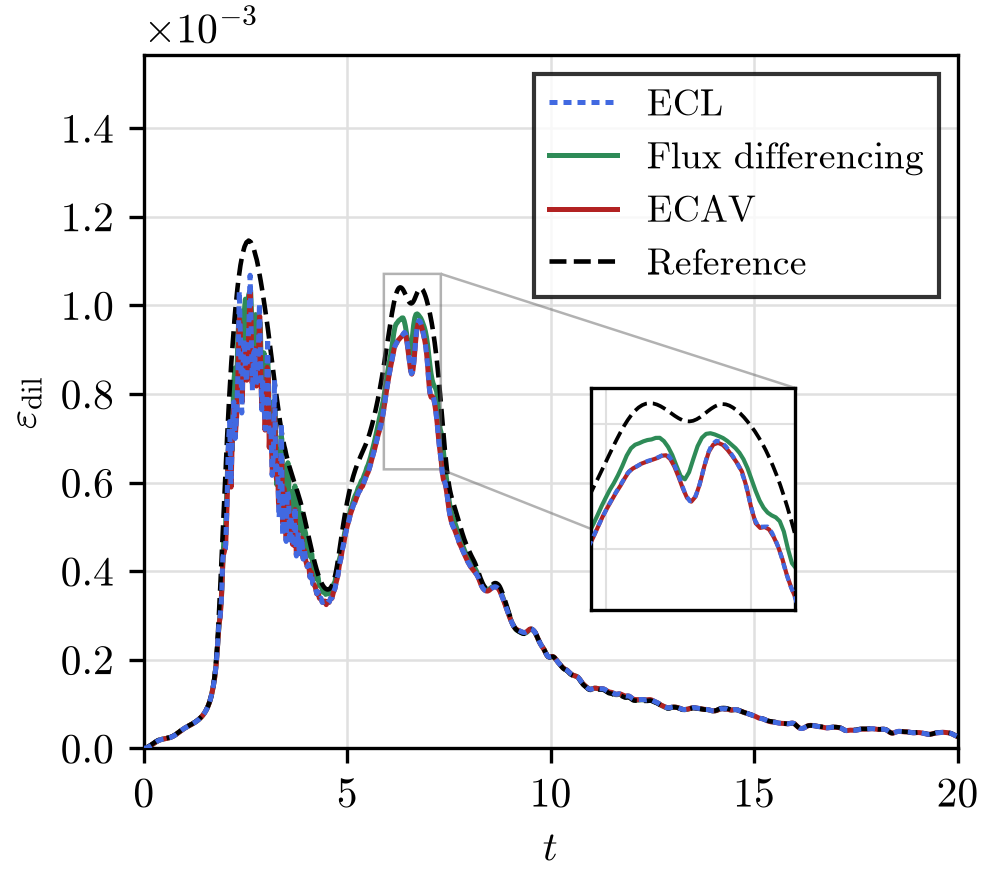}
\caption{Dilatational dissipation rate $\varepsilon_{\mathrm{dil}}$}
\label{fig:tgv-methods-dila-dissipation}
\end{subfigure}
\caption{Supersonic Taylor--Green vortex: comparison of ECL, flux differencing with the Ranocha flux, and ECAV, all using LGL nodes, on the $128^3$ mesh.}
\label{fig:tgv-methods}
\end{figure}

Next, we compare ECAV with ECL and with flux differencing using the entropy conservative Ranocha flux \cite{ranocha2018comparison} in Figure~\ref{fig:tgv-methods} on the $128^3$ mesh. All three methods predict nearly identical solenoidal dissipation rates, which closely follow the reference solution. Differences between the methods appear only in the dilatational dissipation rate, which is more sensitive to numerical dissipation. Flux differencing captures both peaks of $\varepsilon_{\mathrm{dil}}$ most accurately, indicating that it is the least dissipative of the three approaches. ECL and ECAV perform very similarly to each other, with slightly lower peak values of $\varepsilon_{\mathrm{dil}}$.

\FloatBarrier
\subsubsection{Gauss-Legendre (GL) collocation}
\label{sec:tgv-gl}

\begin{figure}[!tb]
\centering
\captionsetup[subfigure]{skip=2pt}
\begin{subfigure}[b]{0.495\textwidth}
\centering
\includegraphics[width=\linewidth]{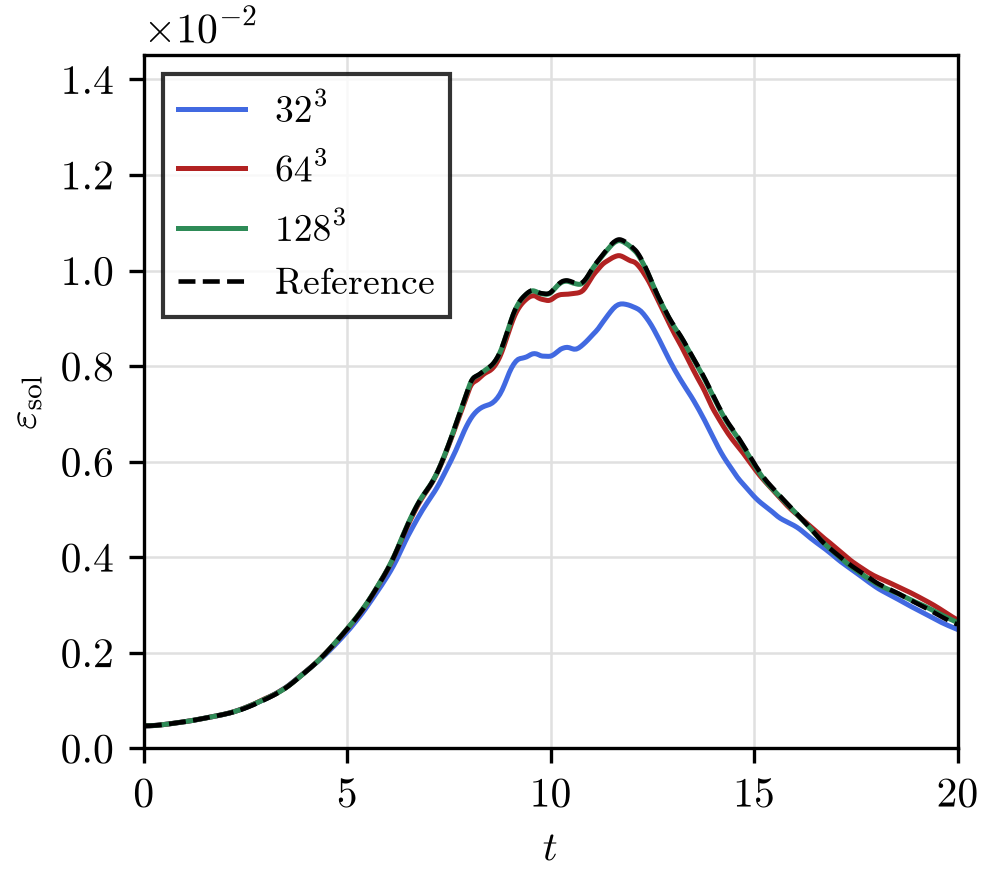}
\caption{Solenoidal dissipation rate $\varepsilon_{\mathrm{sol}}$}
\label{fig:tgv56-tgv57-tgv58-sole-dissipation}
\end{subfigure}\hfill
\begin{subfigure}[b]{0.495\textwidth}
\centering
\includegraphics[width=\linewidth]{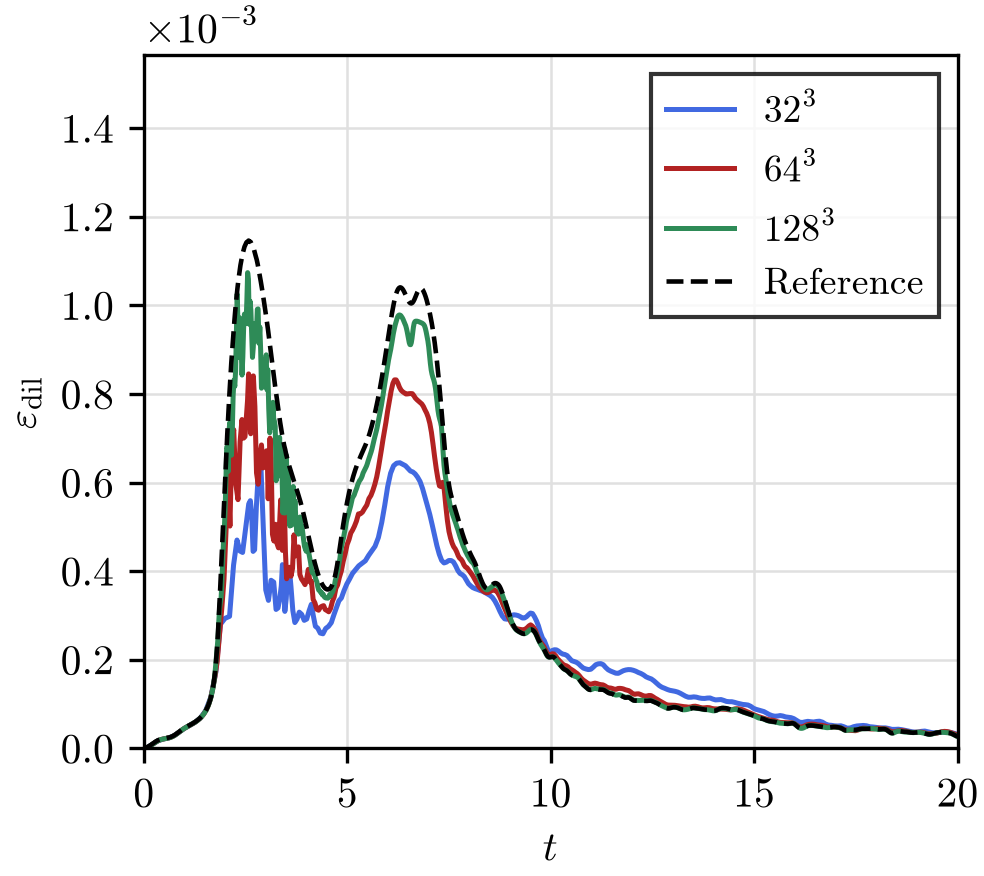}
\caption{Dilatational dissipation rate $\varepsilon_{\mathrm{dil}}$}
\label{fig:tgv56-tgv57-tgv58-dila-dissipation}
\end{subfigure}
\caption{Supersonic Taylor--Green vortex with GL nodes using ECAV: mesh refinement with $32^3$, $64^3$, and $128^3$ elements.}
\label{fig:tgv56-tgv57-tgv58}
\end{figure}

Figure~\ref{fig:tgv56-tgv57-tgv58} shows the same mesh refinement study for a collocation DG discretization using Gauss-Legendre (GL) nodes with ECAV, which we refer to as the GL discretization. The comparison between GL and LGL nodes is intended to highlight the relationship between quadrature accuracy and the magnitude of the entropy correction. 
We note that one key change to the discretization when using GL nodes is that interface fluxes are evaluated in terms of the projected entropy variables $\bm{v}_h$ (i.e., the entropy projection) \cite{chan2019efficient, chan2025entropyAV}. Including this step ensures that, for an entropy stable interface flux, the interface contributions are also entropy stable. However, because it is not clear how to enforce admissibility of the interpolated entropy variables while retaining local conservation, GL collocation schemes have not been applied to problems with strong shocks. 

\begin{figure}[!tb]
\centering
\includegraphics[width=0.75\textwidth]{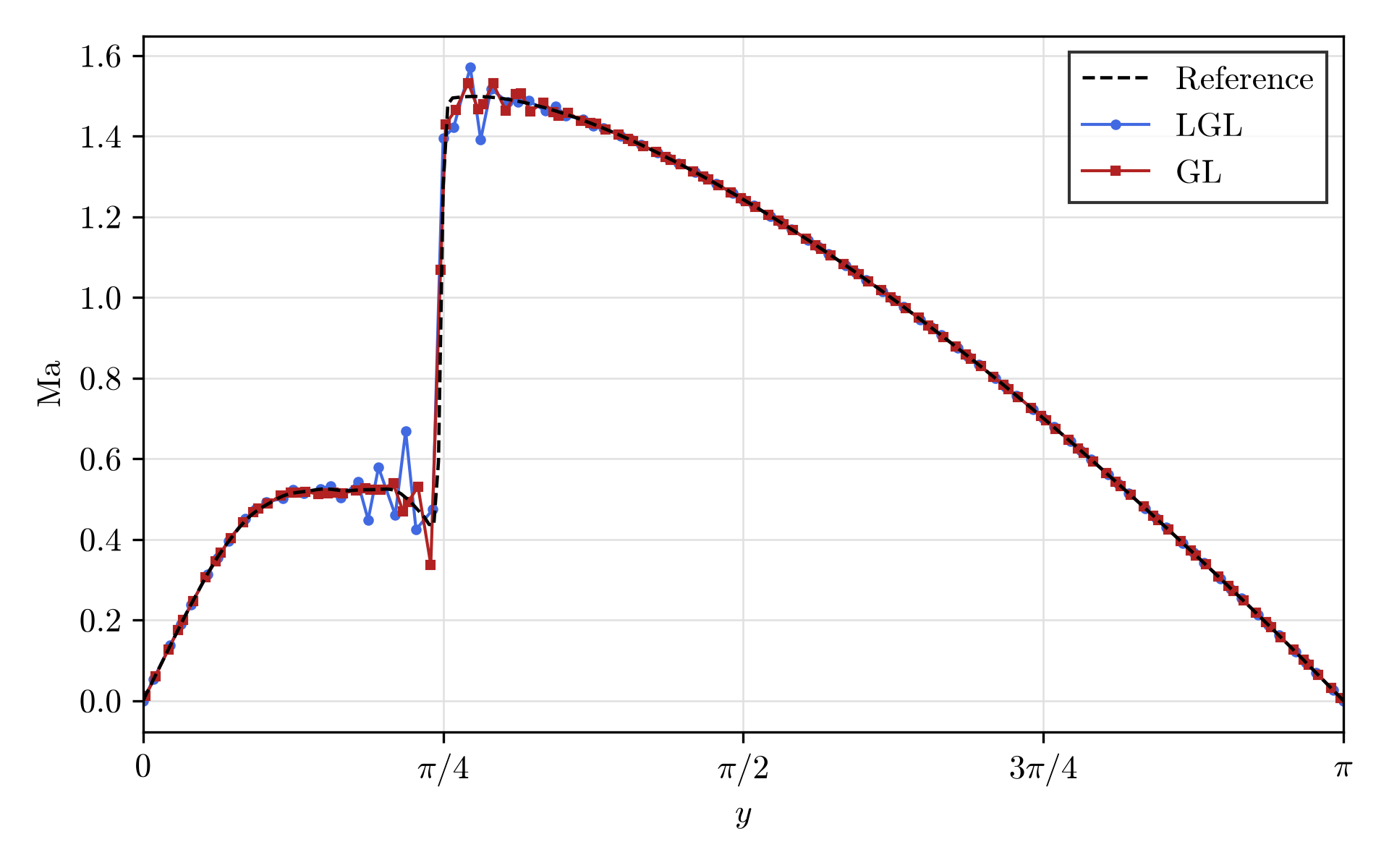}
\caption{Supersonic Taylor--Green vortex: Mach number along the line $x = z = \pi$ for $y \in [0, \pi]$ at $t = 2.5$, computed with LGL and GL nodes using ECAV on a mesh of $64^3$ elements. Markers denote the values at the LGL and Gauss nodes, respectively.}
\label{fig:tgv-mach-profile}
\end{figure}

Figure~\ref{fig:tgv-mach-profile} shows the Mach number along the line $x = z = \pi$ at $t = 2.5$ on the $64^3$ mesh, together with a reference solution \cite{chapelier2024comparison} computed using OpenSBLI on a $512^3$ mesh. Away from the shock located near $y \approx \pi/4$, the profiles obtained with the LGL and GL discretizations are nearly indistinguishable from the reference solution. Near the shock, the LGL discretization produces larger oscillations than the GL discretization on both sides of the shock.

\begin{figure}[!htbp]
\centering
\captionsetup[subfigure]{skip=0pt}
\captionsetup{skip=4pt}
\begin{subfigure}[b]{0.44\textwidth}
\centering
\includegraphics[width=\linewidth]{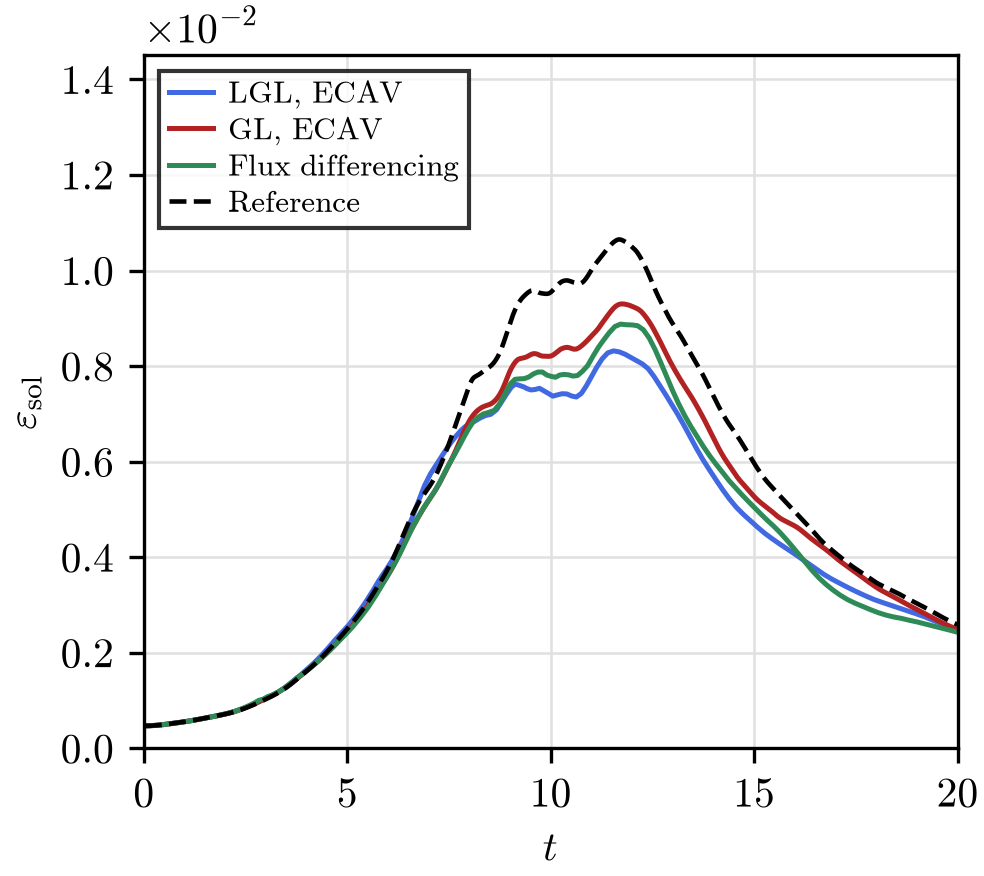}
\caption{$\varepsilon_{\mathrm{sol}}$, $32^3$ mesh}
\label{fig:tgv-lgl-gl-fd-32-sole}
\end{subfigure}\hspace{4mm}
\begin{subfigure}[b]{0.44\textwidth}
\centering
\includegraphics[width=\linewidth]{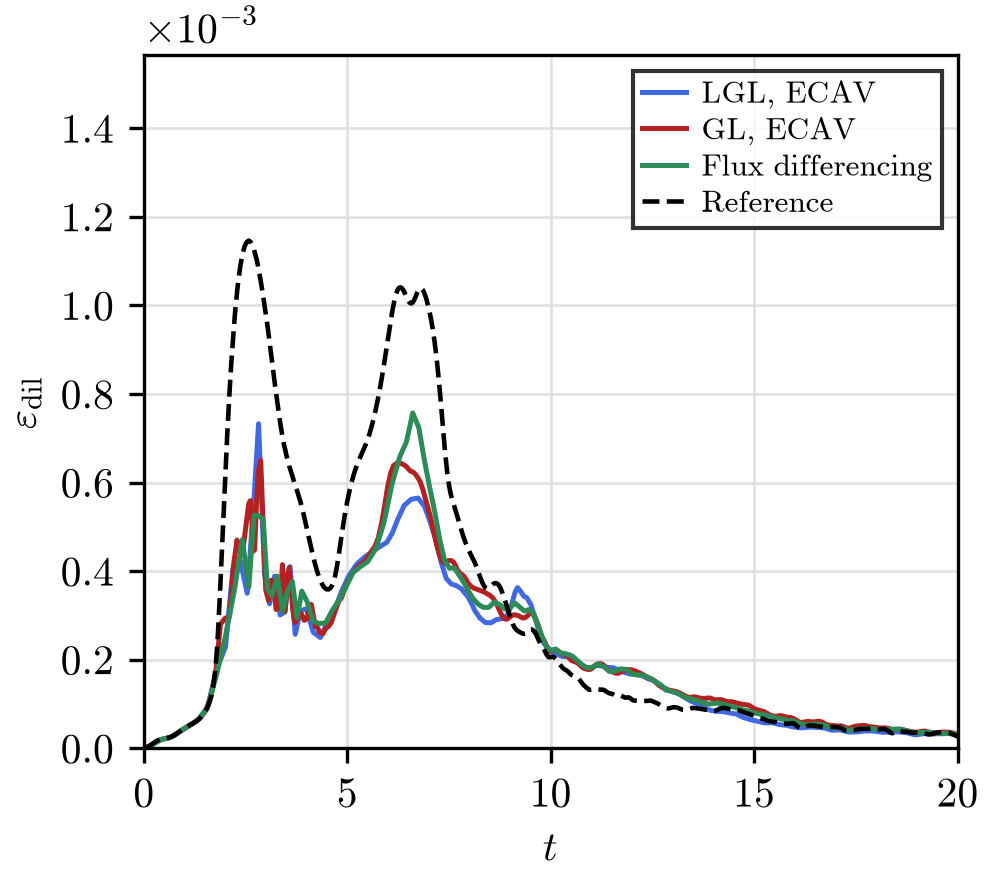}
\caption{$\varepsilon_{\mathrm{dil}}$, $32^3$ mesh}
\label{fig:tgv-lgl-gl-fd-32-dila}
\end{subfigure}

\vspace{0pt}
\begin{subfigure}[b]{0.44\textwidth}
\centering
\includegraphics[width=\linewidth]{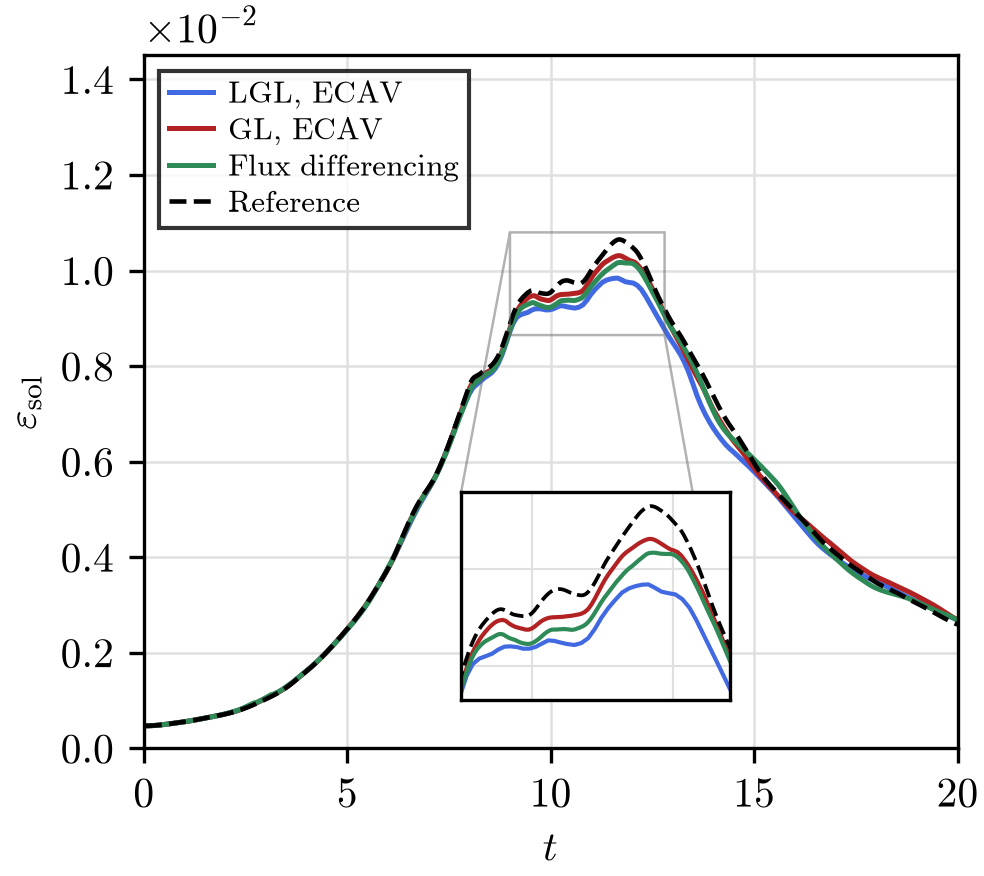}
\caption{$\varepsilon_{\mathrm{sol}}$, $64^3$ mesh}
\label{fig:tgv-lgl-gl-fd-64-sole}
\end{subfigure}\hspace{4mm}
\begin{subfigure}[b]{0.44\textwidth}
\centering
\includegraphics[width=\linewidth]{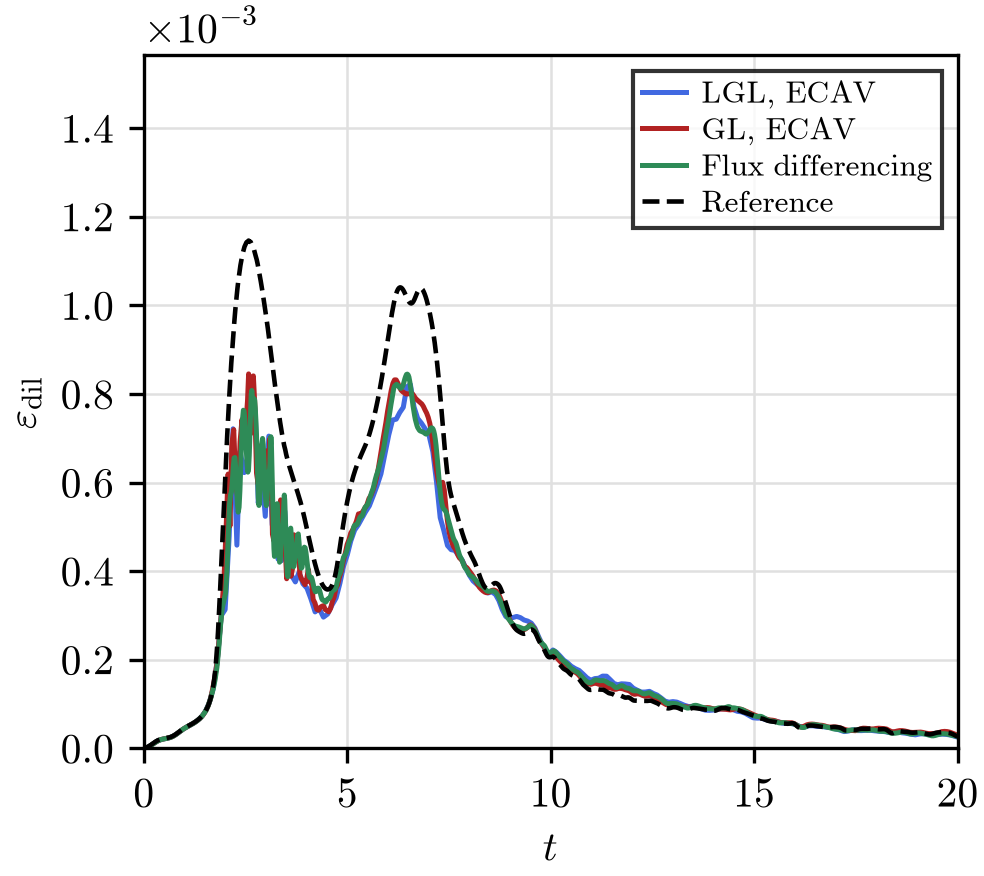}
\caption{$\varepsilon_{\mathrm{dil}}$, $64^3$ mesh}
\label{fig:tgv-lgl-gl-fd-64-dila}
\end{subfigure}

\vspace{0pt}
\begin{subfigure}[b]{0.44\textwidth}
\centering
\includegraphics[width=\linewidth]{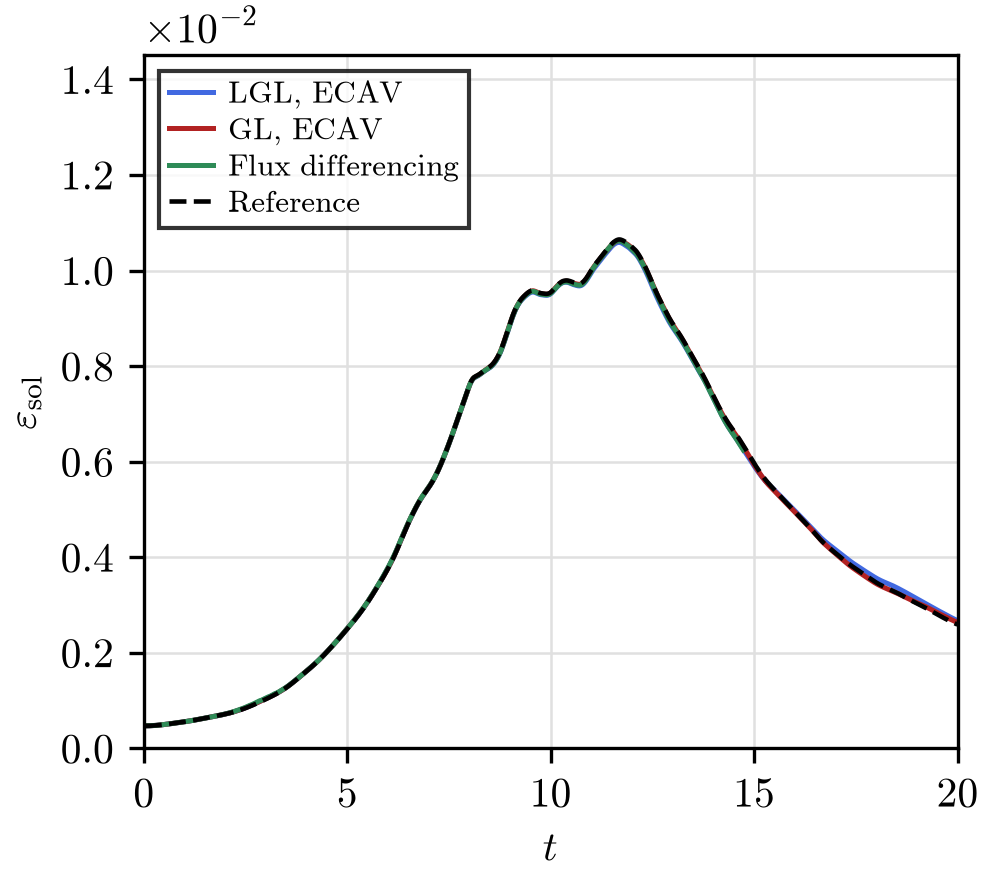}
\caption{$\varepsilon_{\mathrm{sol}}$, $128^3$ mesh}
\label{fig:tgv-lgl-gl-fd-128-sole}
\end{subfigure}\hspace{4mm}
\begin{subfigure}[b]{0.44\textwidth}
\centering
\includegraphics[width=\linewidth]{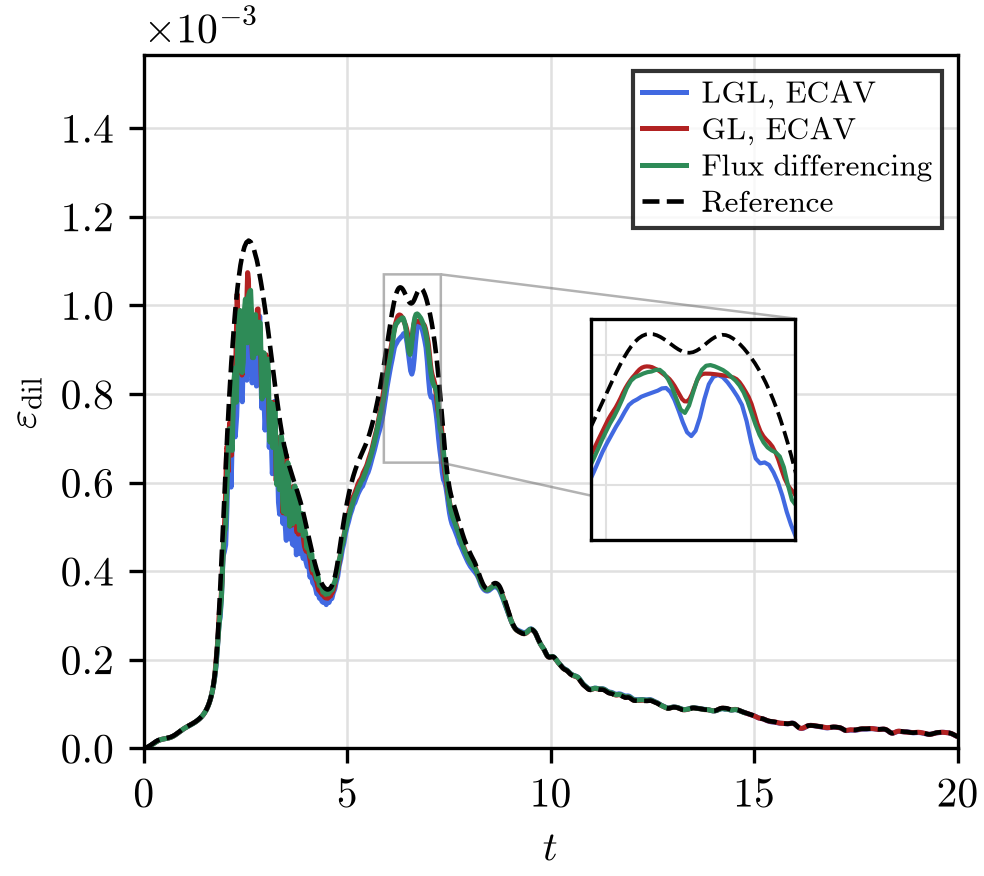}
\caption{$\varepsilon_{\mathrm{dil}}$, $128^3$ mesh}
\label{fig:tgv-lgl-gl-fd-128-dila}
\end{subfigure}
\caption{Supersonic Taylor--Green vortex: comparison of the LGL and GL discretizations using ECAV with flux differencing using the Ranocha flux on LGL nodes. Top: $32^3$ mesh. Middle: $64^3$ mesh. Bottom: $128^3$ mesh.}
\label{fig:tgv-lgl-gl-fd}
\end{figure}

Figure~\ref{fig:tgv-lgl-gl-fd} compares the LGL and GL discretizations with flux differencing using the Ranocha flux on LGL nodes on each mesh. On coarse meshes, the GL discretization yields noticeably larger dissipation rates than the LGL discretization. On the $32^3$ mesh, the GL discretization predicts a larger peak of $\varepsilon_{\mathrm{sol}}$, closer to the reference, and also captures a larger second peak of $\varepsilon_{\mathrm{dil}}$. The difference between the two discretizations decreases as the mesh is refined: on the $64^3$ mesh, the GL discretization remains slightly closer to the reference near the peak of $\varepsilon_{\mathrm{sol}}$, and on the $128^3$ mesh both discretizations produce nearly identical values of $\varepsilon_{\mathrm{sol}}$, with small differences remaining only near the peaks of $\varepsilon_{\mathrm{dil}}$. 

Overall, the GL discretization is less dissipative than the LGL discretization, and this advantage is most pronounced on under-resolved meshes. We attribute this to the smaller quadrature error of GL nodes when computing the entropy residual, since GL quadrature with $N+1$ nodes is exact for polynomials of degree $2N+1$, compared to degree $2N-1$ for LGL quadrature. Combined with the results in Figure~\ref{fig:tgv-methods}, Figure~\ref{fig:tgv-lgl-gl-fd} indicates that using GL nodes largely closes the gap in dilatational dissipation between ECAV and flux differencing.

\subsection{Daru--Tenaud shock tube}

We next consider the Daru--Tenaud viscous shock tube \cite{daru2009numerical} at $\mathrm{Re} = 1000$ on the domain $[0, 1] \times [0, 0.5]$. The initial condition is
\begin{equation}
\bm{u}(x, y) =
\begin{cases}
\bm{u}_L, & x < 0.5, \\
\bm{u}_R, & \text{otherwise},
\end{cases}
\qquad
\bm{u}_L = \begin{bmatrix} \rho_L \\ u_L \\ v_L \\ p_L \end{bmatrix} = \begin{bmatrix} 120.0 \\ 0.0 \\ 0.0 \\ \frac{120.0}{\gamma} \end{bmatrix},
\qquad
\bm{u}_R = \begin{bmatrix} \rho_R \\ u_R \\ v_R \\ p_R \end{bmatrix} = \begin{bmatrix} 1.2 \\ 0.0 \\ 0.0 \\ \frac{1.2}{\gamma} \end{bmatrix},
\label{eq:daru-ic}
\end{equation}
where $\gamma = 1.4$ and $\mathrm{Pr} = 0.73$. We enforce reflective wall boundary conditions on $[0, 1] \times \{0.5\}$ and adiabatic no-slip wall boundary conditions on $[0, 1] \times \{0\} \cup \{0\} \times [0, 0.5] \cup \{1\} \times [0, 0.5]$ following \cite{chan2022entropy, hindenlang2020stability}. We discretize the domain using a uniform quadrilateral mesh with $2K_{1D} \times K_{1D}$ elements, and both ECAV and ECL use a collocation DGSEM discretization on LGL nodes. The solution is visualized using numerical Schlieren plots.

\begin{sidewaysfigure}
\centering
\begin{subfigure}[b]{0.48\textwidth}
\centering
\includegraphics[width=\linewidth]{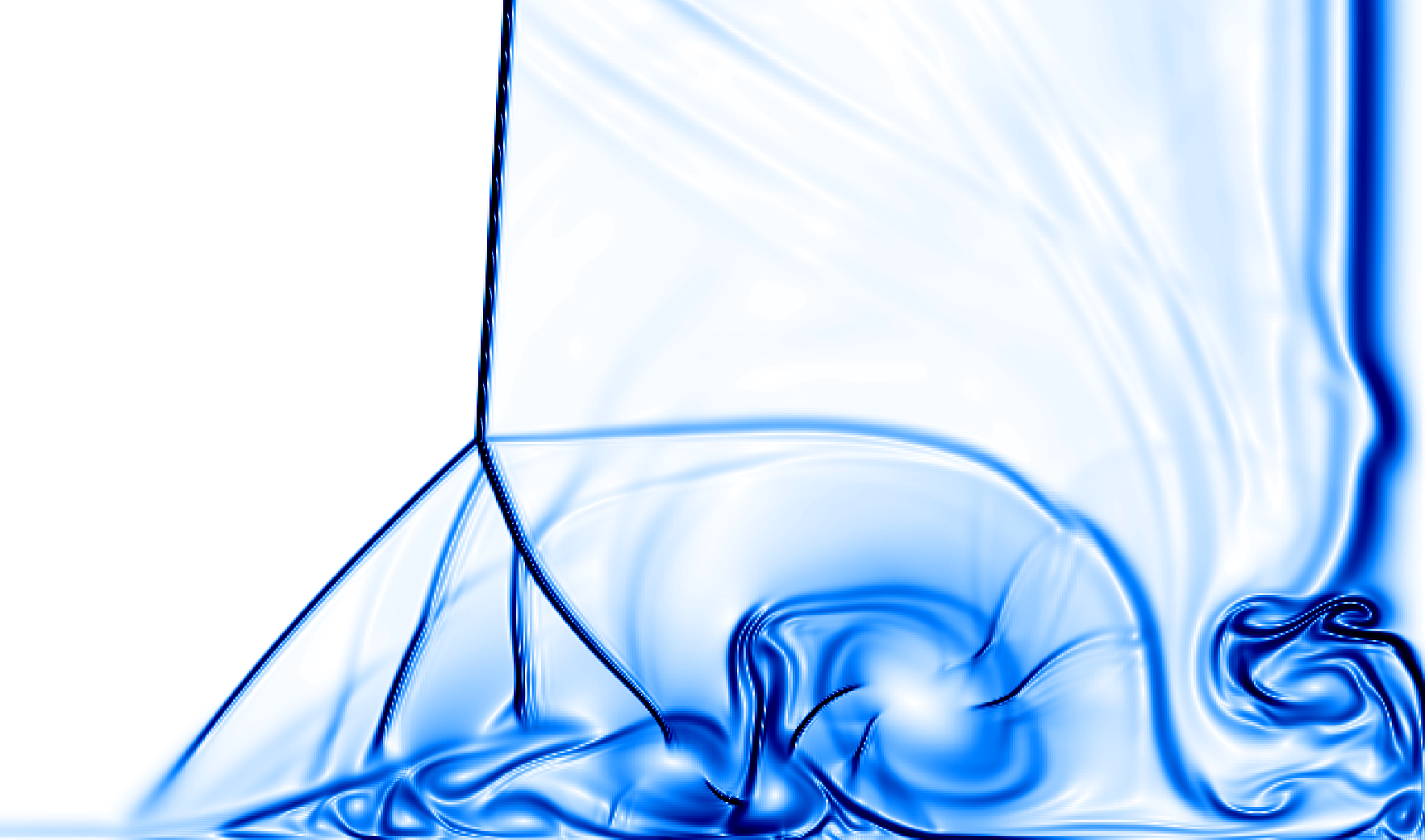}
\caption{ECAV, degree $N=1$, uniform mesh of $1024 \times 512$ elements}
\label{fig:daru-N1}
\end{subfigure}\hfill
\begin{subfigure}[b]{0.48\textwidth}
\centering
\includegraphics[width=\linewidth]{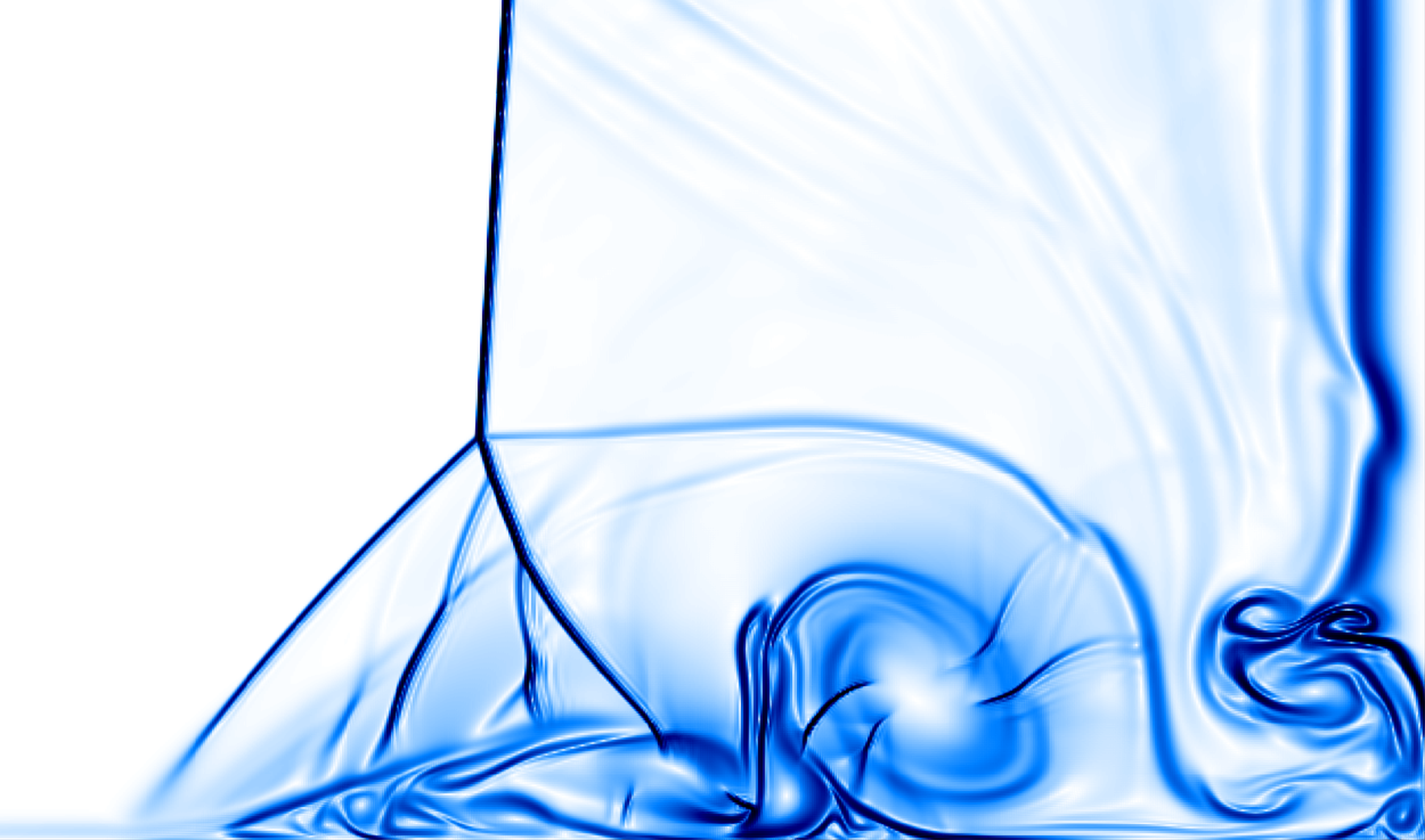}
\caption{ECL, degree $N=1$, uniform mesh of $1024 \times 512$ elements}
\label{fig:daru-ecl-N1}
\end{subfigure}

\vspace{1em}
\begin{subfigure}[b]{0.48\textwidth}
\centering
\includegraphics[width=\linewidth]{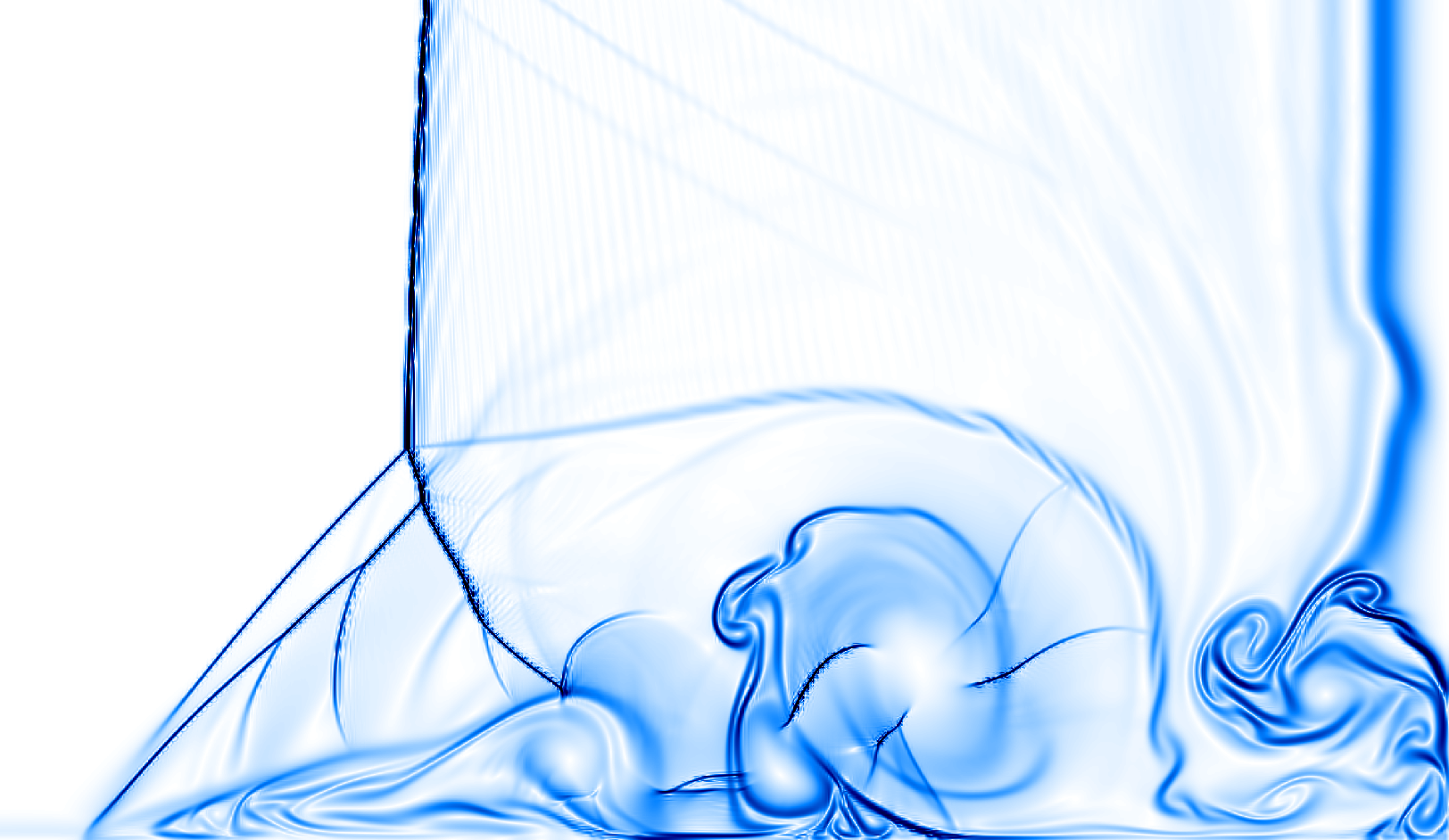}
\caption{ECAV, degree $N=3$, uniform mesh of $512 \times 256$ elements}
\label{fig:daru-N3}
\end{subfigure}\hfill
\begin{subfigure}[b]{0.48\textwidth}
\centering
\includegraphics[width=\linewidth]{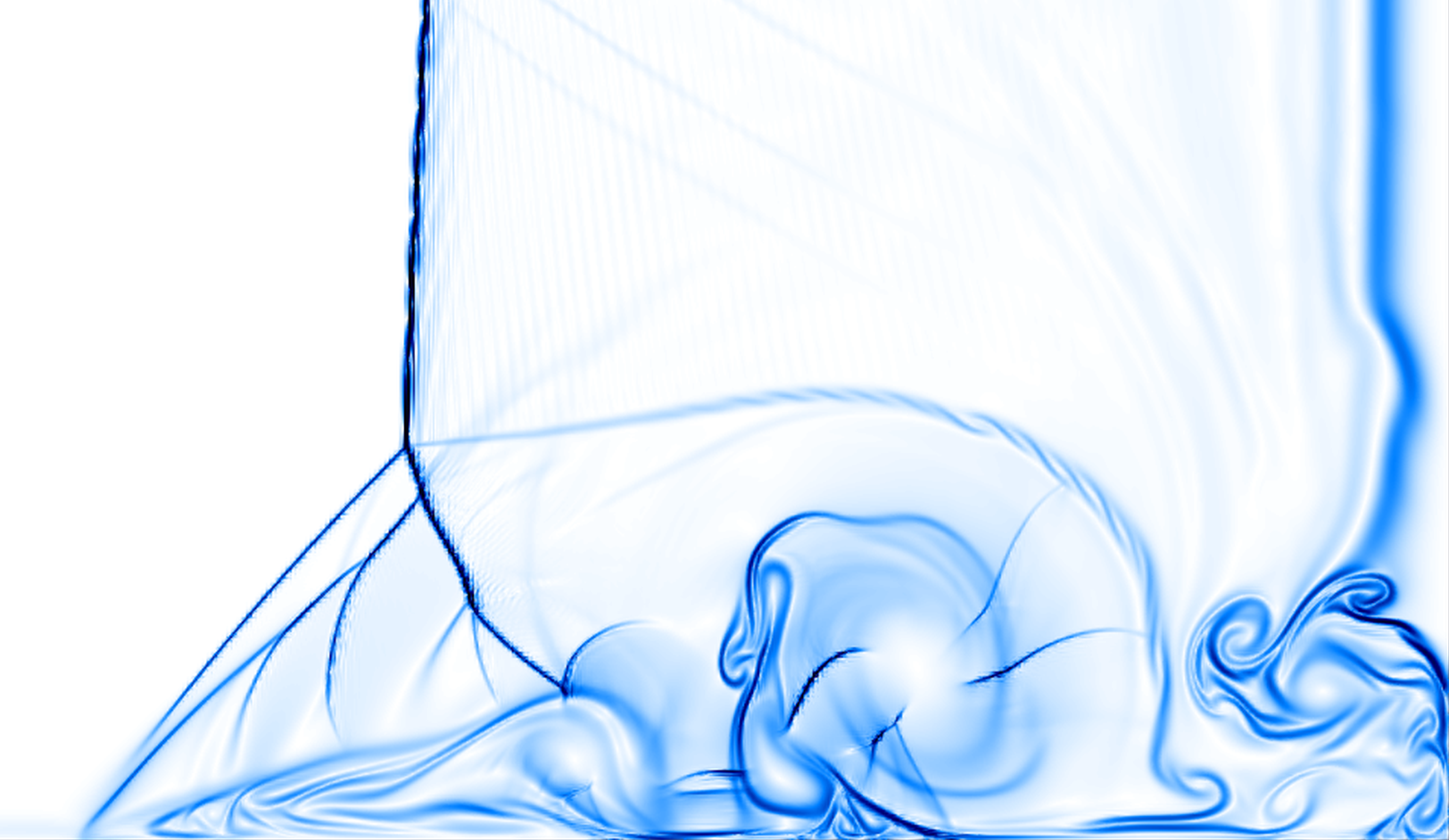}
\caption{ECL, degree $N=3$, uniform mesh of $512 \times 256$ elements}
\label{fig:daru-ecl-N3}
\end{subfigure}
\caption{Numerical Schlieren plots for the Daru--Tenaud viscous shock tube at $\mathrm{Re}=1000$. Left: ECAV. Right: ECL. Top: degree $N=1$ DGSEM discretization. Bottom: degree $N=3$ DGSEM discretization.}
\label{fig:daru-N1-N3}
\end{sidewaysfigure}

\begin{figure}[!tb]
\centering
\includegraphics[width=0.85\textwidth]{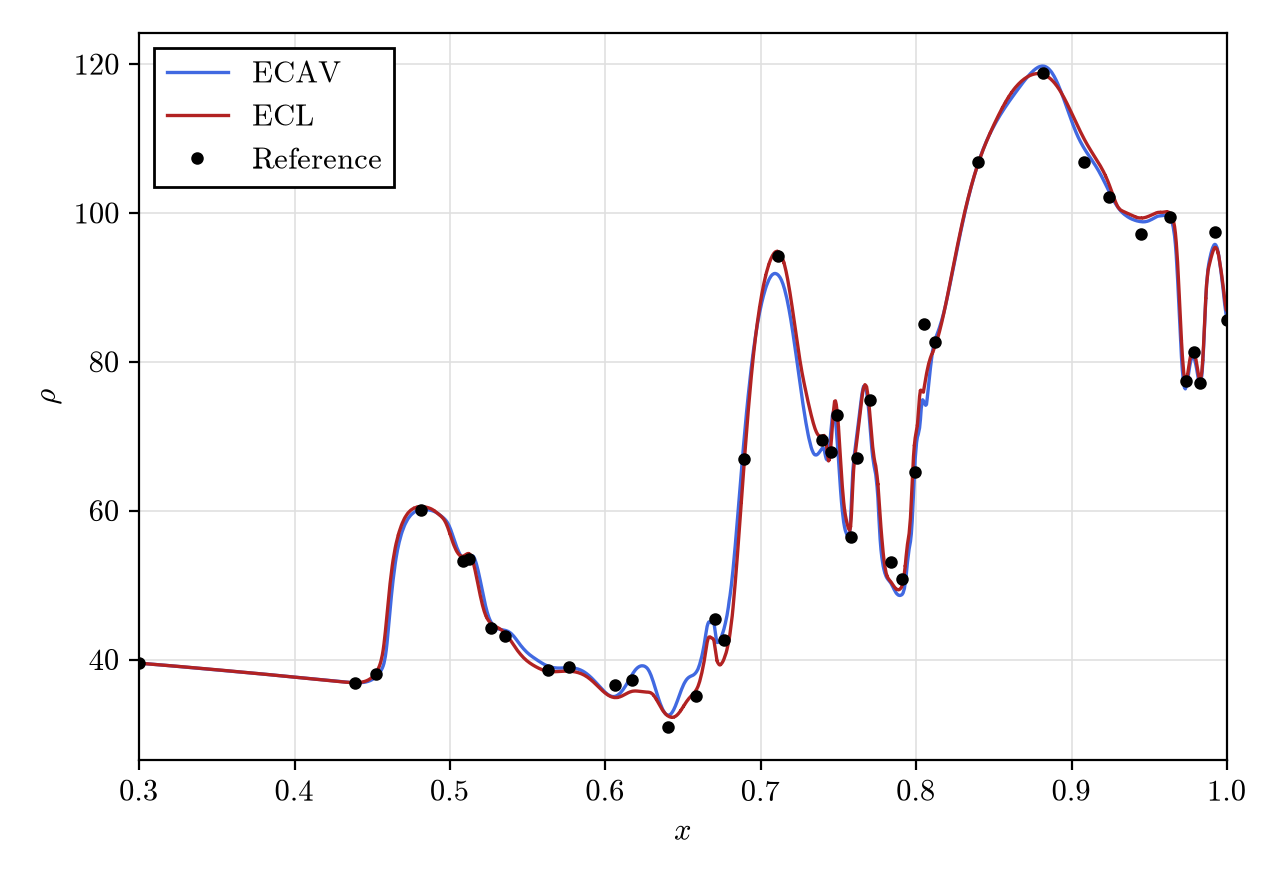}
\caption{Density along the bottom wall for the Daru--Tenaud viscous shock tube at $\mathrm{Re}=1000$. Solid lines: ECAV and ECL with degree $N=3$ DGSEM on a uniform mesh of $512 \times 256$ elements. Markers: grid-converged reference solution of Zhou et al.~\cite{zhou2018grid}.}
\label{fig:daru-weno5}
\end{figure}

Figure~\ref{fig:daru-N1-N3} shows numerical Schlieren plots computed using ECAV and ECL with a degree $N=1$ DGSEM discretization on a $1024 \times 512$ mesh and a degree $N=3$ DGSEM discretization on a $512 \times 256$ mesh. Figure~\ref{fig:daru-weno5} compares the density along the bottom wall computed using ECAV and ECL with the degree $N=3$ discretization against the grid-converged reference solution of Zhou et al.~\cite{zhou2018grid}. Small discrepancies are observed in some of the local peak values of the density, which we attribute to insufficient mesh resolution. The density profile computed using ECL agrees slightly better with the reference solution than that computed using ECAV, for example near the peak at $x \approx 0.71$. The numerical Schlieren plots obtained with ECL and ECAV in Figure~\ref{fig:daru-N1-N3} exhibit only minor qualitative differences.

We note that the Daru-Tenaud tube was previously solved using EC flux differencing combined with a positivity-preserving limiter in  \cite{lin2023positivity}. Unlike EC flux differencing, both ECAV and ECL ran stably without a positivity-preserving limiter. Comparison results reported in \cite{duan2026compact} show that the ECAV and ECL solutions achieve accuracy similar to EC flux differencing for this problem, though the meshes used in \cite{lin2023positivity, duan2026compact} are slightly more resolved than the meshes used in this work.

\subsection{Strong vortex--shock interaction}
\label{sec:vortex-shock}

The final experiment we consider is the inviscid strong vortex--shock wave interaction test case CI2 from the 5th International Workshop on High-Order CFD Methods \cite{how5ci2}, in which a strong vortex with maximum Mach number $\mathrm{Ma}_v = 0.9$ is advected through a stationary Mach 1.5 normal shock. The domain is $[0,2] \times [0,1]$ with $\gamma = 1.4$. The shock is located at $x = 0.5$, with the upstream state $\rho = 1$, $v_x = \mathrm{Ma}_s \sqrt{\gamma}$, $v_y = 0$, $p = 1$ and the downstream state given by the Rankine--Hugoniot conditions. The vortex is initially centered at $(0.25, 0.5)$ upstream of the shock, with inner and outer radii $a = 0.075$ and $b = 0.175$. A supersonic inflow condition is imposed at $x = 0$, a characteristic outflow condition is imposed at $x = 2$, and slip wall conditions are imposed at $y = 0$ and $y = 1$. All simulations are run until final time $t = 0.7$.

All simulations use a DGSEM discretization of polynomial degree $N = 3$ on LGL nodes on a uniform mesh of $200 \times 100$ quadrilateral elements ($h = 1/100$). We compare an entropy stable flux differencing DG formulation (using the entropy conservative flux of Ranocha), entropy stable flux differencing with subcell shock capturing of \cite{hennemann2021provably}, ECL, and ECAV (where the baseline high order discretization is weak form DG). All formulations use the HLLC flux as the surface and/or subcell finite volume flux, and all simulations are integrated in time using the low-storage Runge--Kutta method \texttt{CarpenterKennedy2N54} with a CFL number of 1. No positivity-preserving limiter was necessary for this problem. 

\begin{figure}[!tb]
\centering
\captionsetup[subfigure]{skip=1pt}
\begin{subfigure}[b]{0.48\textwidth}
\centering
\includegraphics[width=\linewidth]{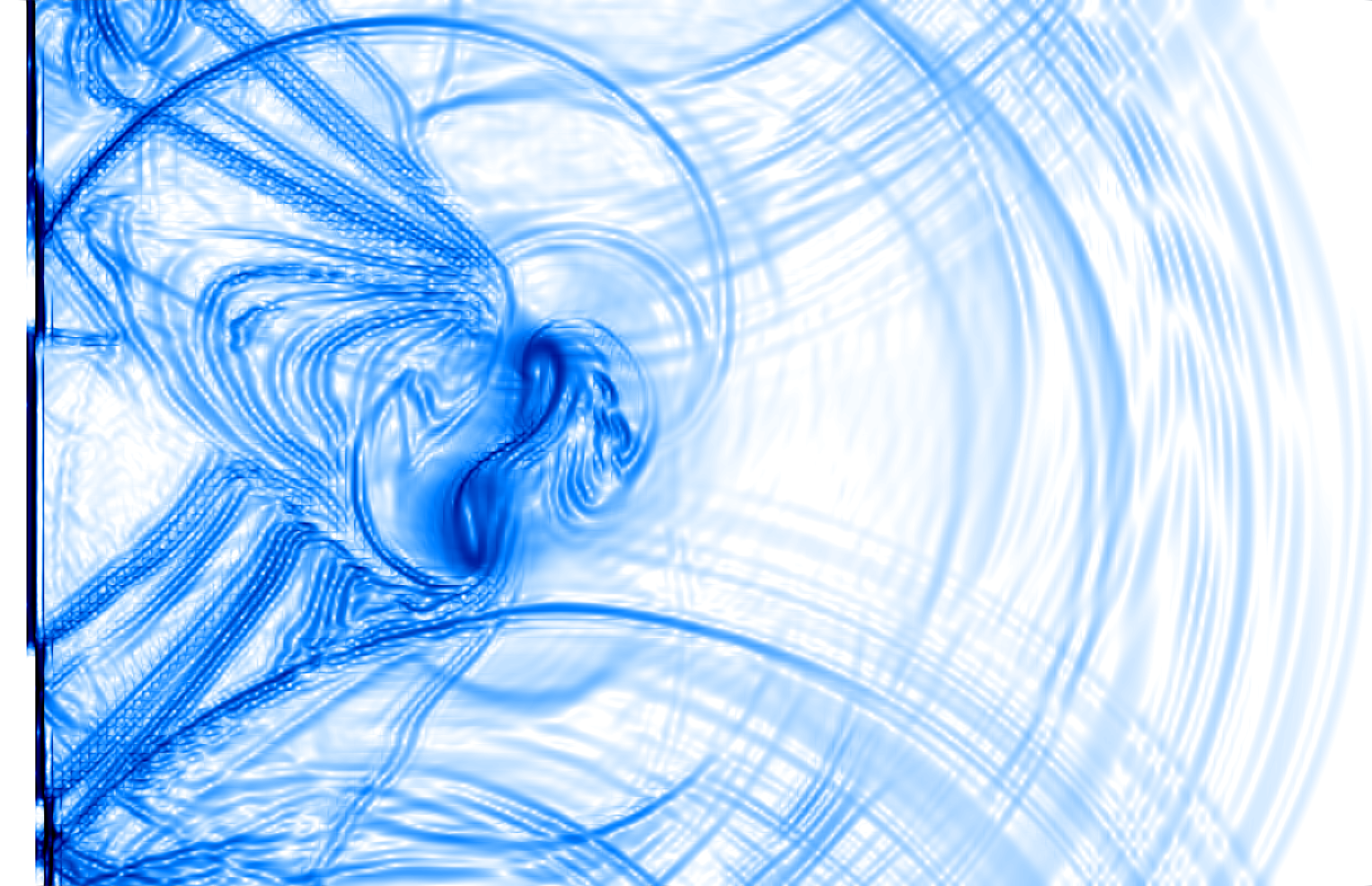}
\caption{Flux differencing}
\label{fig:ci2-fd}
\end{subfigure}\hspace{1mm}
\begin{subfigure}[b]{0.48\textwidth}
\centering
\includegraphics[width=\linewidth]{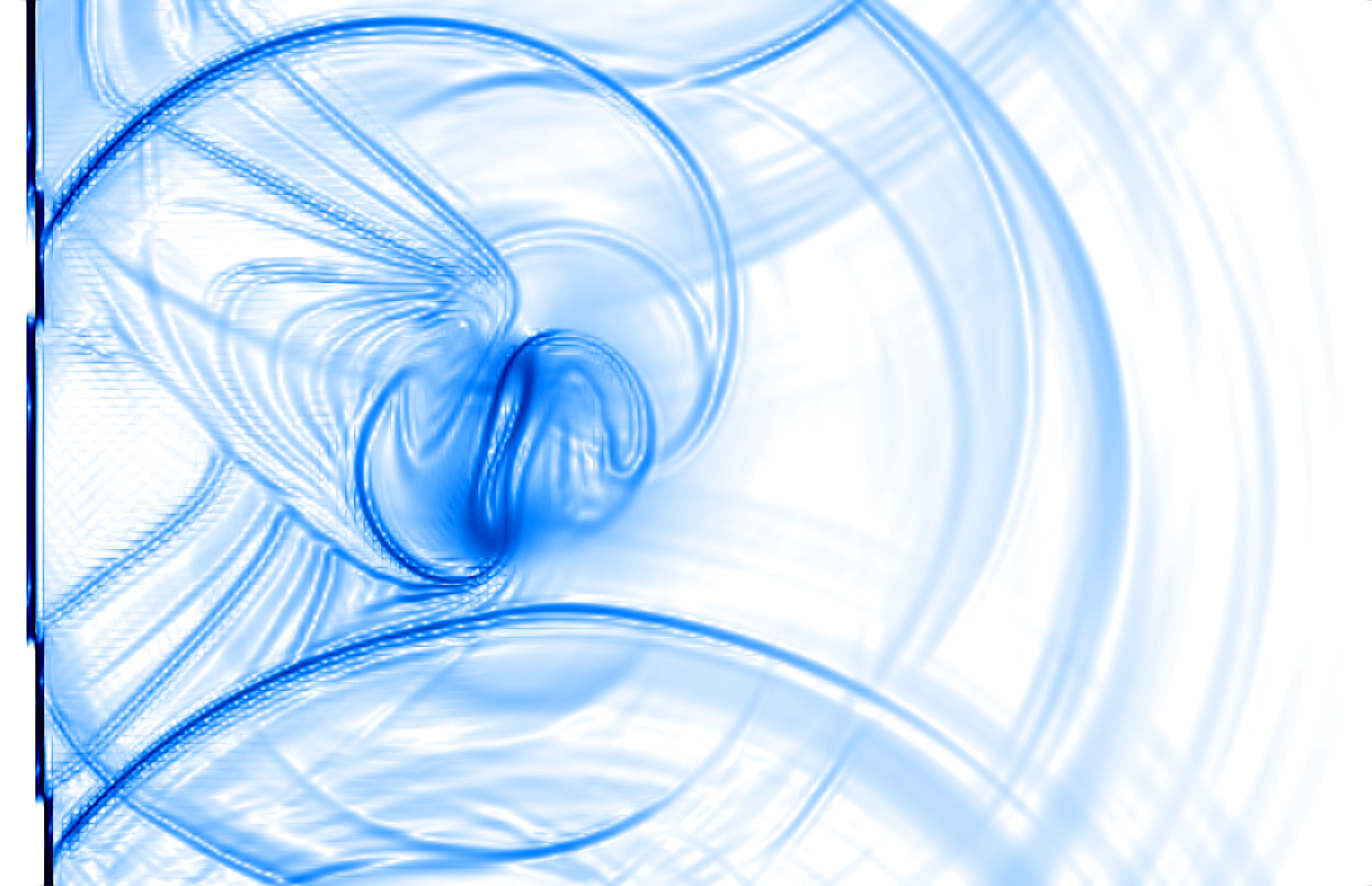}
\caption{Flux differencing with shock capturing}
\label{fig:ci2-fd-sc}
\end{subfigure}
\vspace{0.5em}
\begin{subfigure}[b]{0.48\textwidth}
\centering
\includegraphics[width=\linewidth]{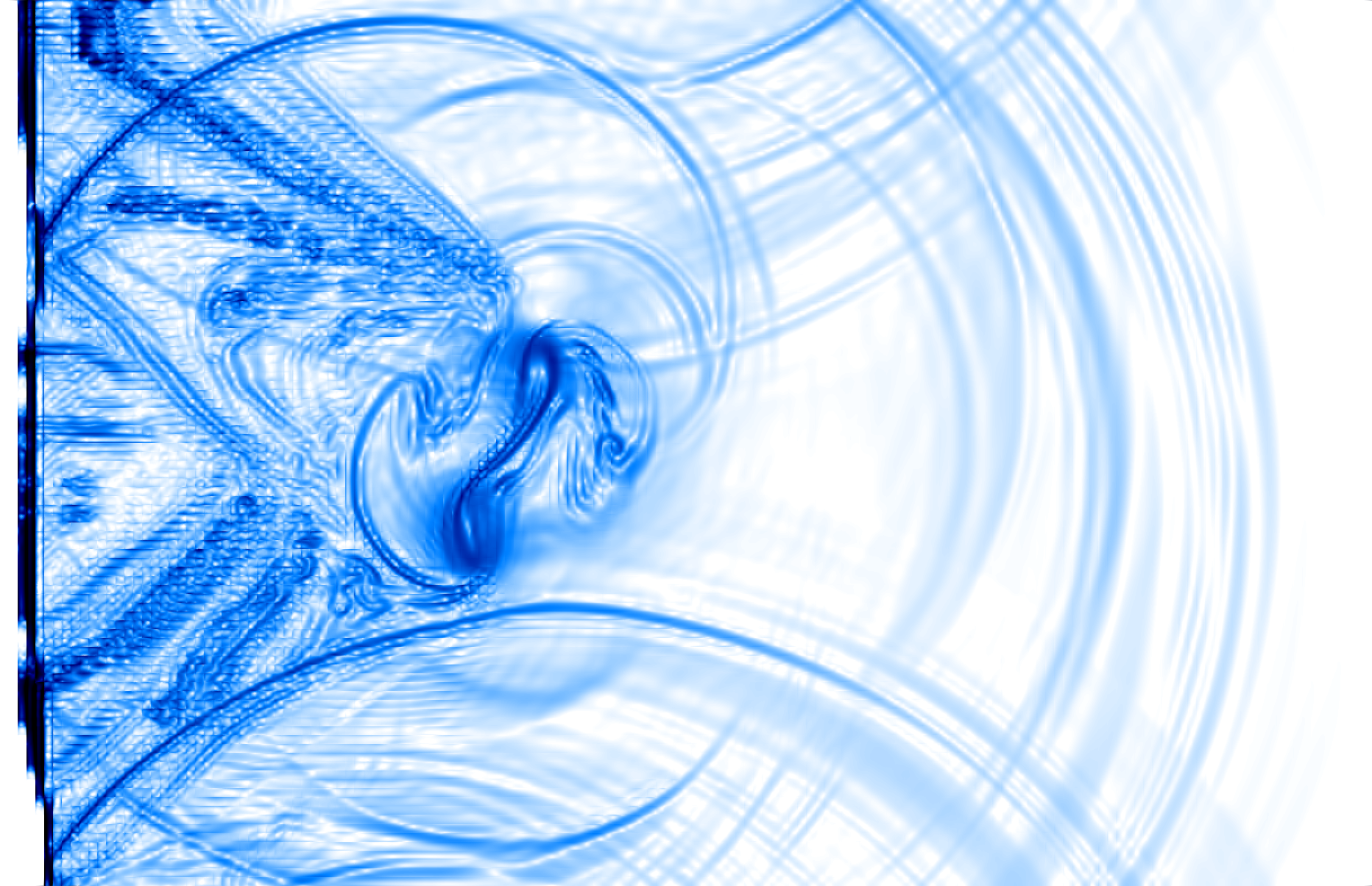}
\caption{ECL}
\label{fig:ci2-ecl}
\end{subfigure}\hspace{1mm}
\begin{subfigure}[b]{0.48\textwidth}
\centering
\includegraphics[width=\linewidth]{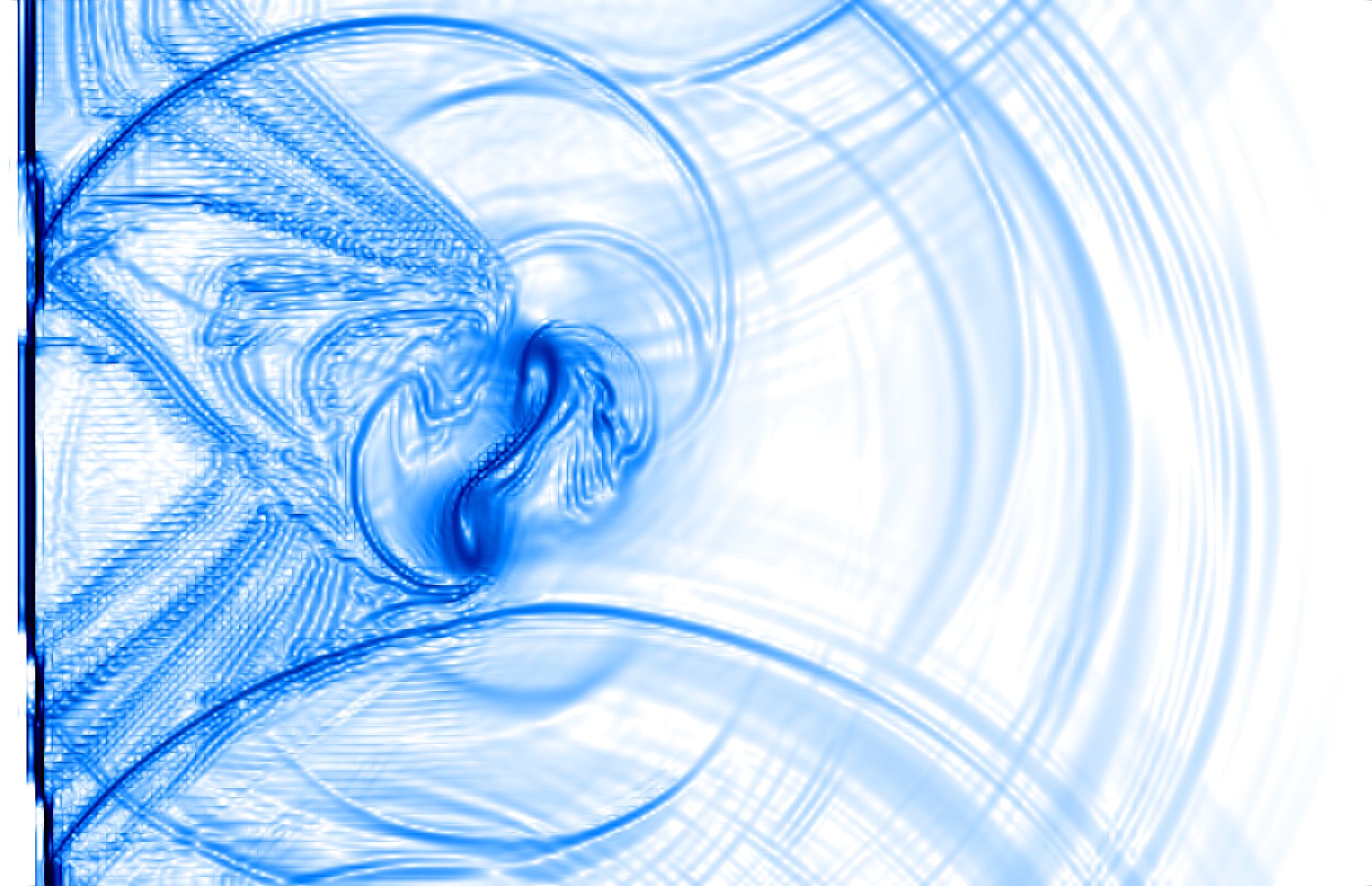}
\caption{ECAV}
\label{fig:ci2-ecav}
\end{subfigure}
\caption{Numerical Schlieren images for the strong vortex--shock interaction at $t = 0.7$ using degree $N=3$ DGSEM and a uniform quadrilateral mesh of $200 \times 100$ elements.}
\label{fig:ci2-rq100}
\end{figure}

Figure~\ref{fig:ci2-rq100} shows numerical Schlieren images of the solutions at $t = 0.7$. We observe significant differences among all methods. All entropy stable discretizations (flux differencing, ECL, and ECAV) run without shock capturing and resolve the fine-scale structures of the deformed vortex, but exhibit noticeable numerical artifacts in the post-shock region. As expected, shock capturing removes most of these numerical artifacts, but results in overly diffusive behavior near the vortex core. Entropy stable flux differencing schemes result in the fewest numerical artifacts for this problem. Unlike in other numerical experiments, ECAV and ECL behave qualitatively differently, with ECL producing more pronounced numerical artifacts than ECAV. We note that  carbuncle-like artifacts have been observed in subcell limiting, and are typically attributed to inaccuracy of the low order subcell FV scheme \cite{rueda2023monolithic}. 

\begin{figure}[!tb]
\centering
\captionsetup[subfigure]{skip=1pt}
\begin{subfigure}[b]{0.48\textwidth}
\centering
\includegraphics[width=\linewidth]{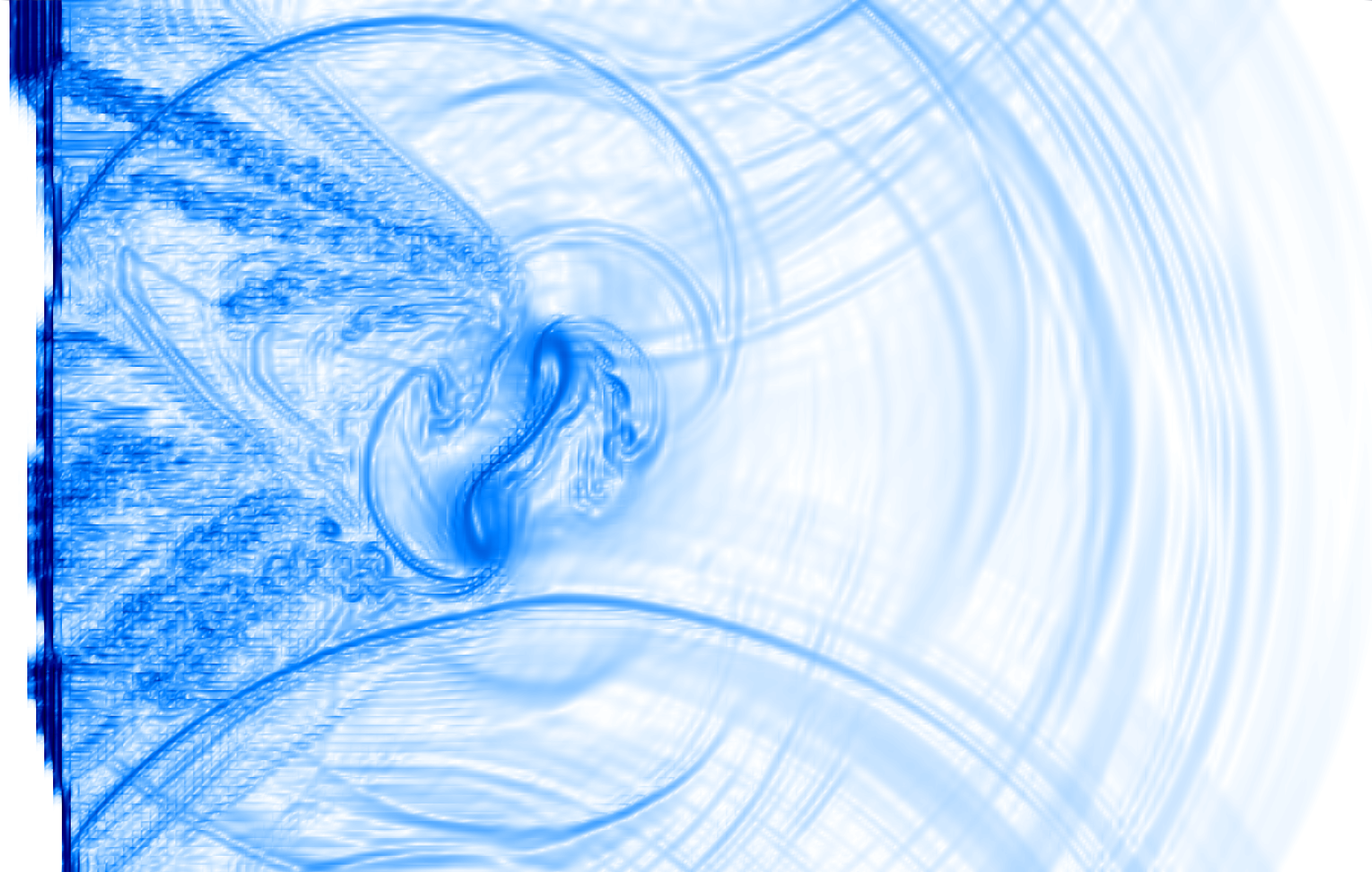}
\caption{Elementwise entropy correction coefficient with subcell FV jump dissipation from \cite{worku2026targeted}}
\label{fig:ci2-ecdiss-jump}
\end{subfigure}\hspace{1mm}
\begin{subfigure}[b]{0.48\textwidth}
\centering
\includegraphics[width=\linewidth]{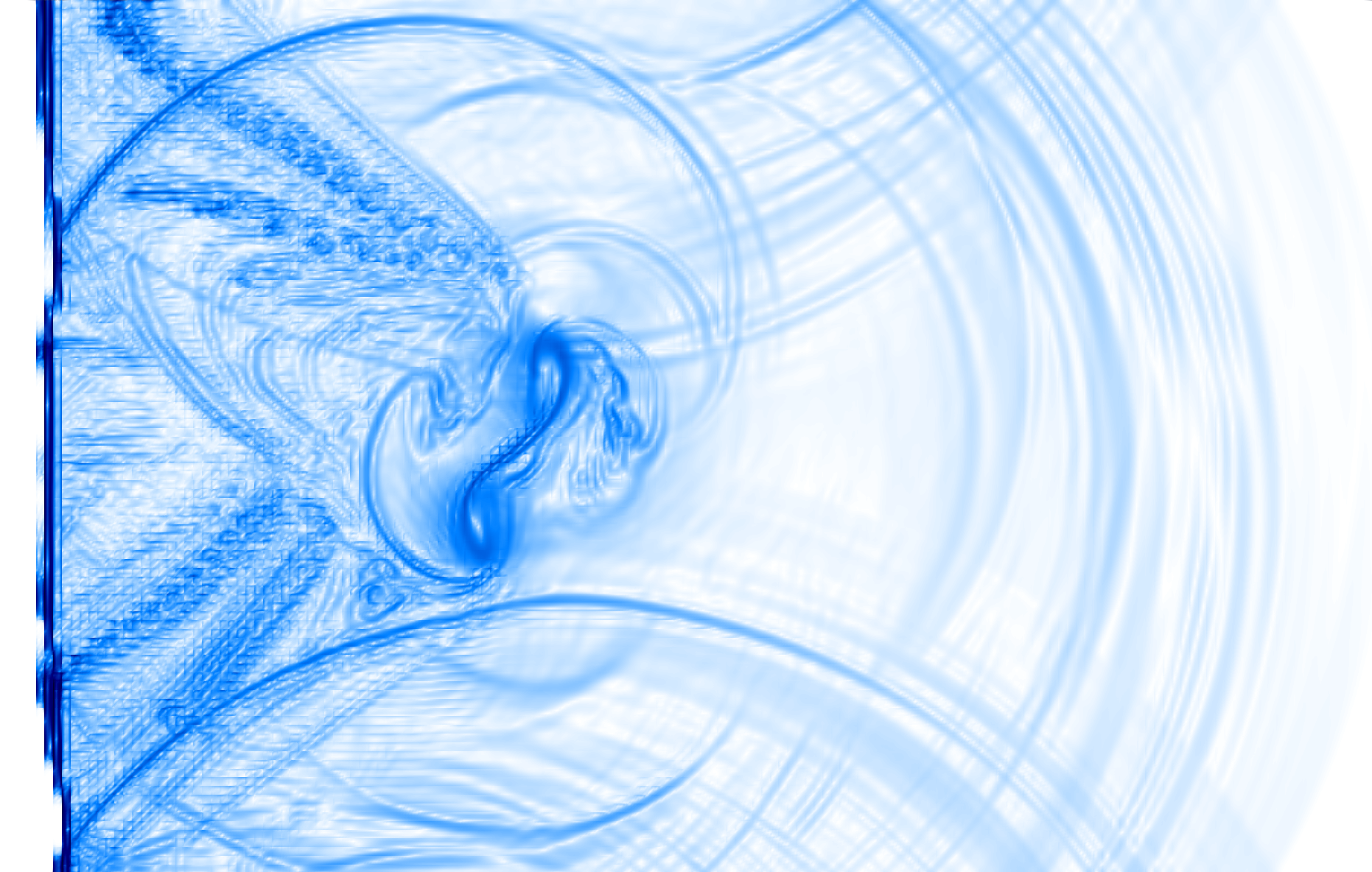}
\caption{Subcell entropy correction coefficient with subcell FV jump dissipation from \cite{liang2026subcell}}
\label{fig:ci2-ecdiss-local-jump}
\end{subfigure}
\caption{Numerical Schlieren images for the strong vortex--shock interaction at $t = 0.7$ using entropy correction with a discrete artificial viscosity based on subcell jump dissipation \cite{liang2026subcell, worku2026targeted}, degree $N=3$ DGSEM, and a uniform quadrilateral mesh of $200 \times 100$ elements.}
\label{fig:ci2-ecdiss}
\end{figure}

To provide additional evidence that these numerical artifacts are due to the use of the finite volume subcell discretization, we compute the vortex-shock interaction using the subcell entropy correction approach of \cite{liang2026subcell}. This approach is similar to ECAV, with two key differences. First, the entropy dissipative artificial viscosity is formed using a discrete graph Laplacian approximation based on jump dissipation terms calculated between neighboring nodes. Second, while one can take the entropy correction coefficient to be constant (as is done in \cite{worku2026targeted}), the authors of \cite{liang2026subcell} derived an explicit expression for the optimal subcell correction coefficient (see also \cite{christner2025entropy_fd}). Figure~\ref{fig:ci2-ecdiss} shows examples of numerical Schlieren plots for both an elementwise constant and optimal subcell entropy correction coefficient. The use of subcell entropy correction coefficients does improve the solution quality compared to an elementwise constant coefficient; however, the numerical artifacts remain more prominent compared to ECAV with a consistent high order discretization of the Laplacian. We hypothesize that the use of finite volume subcells for stabilization produces more prominent ``staircasing''-like numerical artifacts. We expect that ECAV with the optimal subcell-varying coefficient derived in Appendix B of \cite{chan2025entropyAV} would further decrease numerical artifacts. 

\section{Conclusions}
\label{sec:conclusions}

In this work, we investigated different  approaches to enforce a semi-discrete cell entropy inequality for DGSEM discretizations. The first approach, flux differencing, constructs an entropy stable scheme by combining an entropy dissipative interface flux with a DGSEM volume integral reformulated in terms of summation-by-parts operators and an entropy conservative finite volume flux. The second approach, ECL, enforces the cell entropy inequality through limiting using a minimal element-local convex blending of a high order DG discretization with an entropy stable low order subcell finite volume discretization \cite{chan2026nodal}. The third approach, ECAV, adds an artificial viscosity whose magnitude is determined by the cell entropy violation \cite{chan2025entropyAV}. We also presented comparisons to shock capturing where appropriate. 

Numerical experiments show that ECL and ECAV achieve accuracy comparable to each other and agree well with reference solutions. Flux differencing remains slightly less dissipative, but entropy correction approaches produce fewer oscillations near strong shocks and require considerably fewer time steps at high Mach numbers. We also observe that, due to the use of higher accuracy quadrature, GL collocation schemes produce less numerical dissipation under ECAV compared to LGL collocation, and largely close the gap between ECAV and flux differencing. 

In summary, these results indicate that ECL and ECAV behave similarly overall. 
Due to the viscous DG discretization, ECAV is more computationally expensive than ECL in the inviscid setting. Additionally, for problems with strong shocks, it is more straightforward to combine ECL with positivity preserving techniques. However, ECAV is also agnostic to the underlying discretization: since it does not require a compatible low order subcell discretization, it can be used with either LGL or GL nodes. Moreover, we observe that ECAV produces less-pronounced numerical artifacts compared with ECL for the vortex-shock interaction problem. 

\bibliographystyle{plain}
\bibliography{reference}

\end{document}